\documentclass[11pt,reqno,a4paper]{amsart}
\usepackage[utf8]{inputenc}
\usepackage{
    amsmath,  amsfonts, amssymb,  amsthm,   amscd,
    gensymb,  graphicx, comment,  etoolbox, url,
    booktabs, stackrel, mathtools, enumitem, mathdots,  microtype, lmodern, mathrsfs, graphicx, tikz, longtable, tabularx, float, tikz, pst-node, tikz-cd, multirow, tabularx, amscd,  bm, array, makecell, diagbox, booktabs, ragged2e, caption, subcaption }

\usepackage[all]{xy}
\usepackage{makecell,slashbox}

\usepackage{xcolor}
\usepackage[utf8]{inputenc}
\usepackage{microtype, fullpage, wrapfig,textcomp,mathrsfs,csquotes,fbb}
\usepackage[colorlinks=true, linkcolor=blue, citecolor=blue, urlcolor=blue, breaklinks=true]{hyperref}
\usepackage[capitalise]{cleveref}
\usepackage{todonotes}
\usetikzlibrary{positioning}
\usetikzlibrary{shapes,arrows.meta,calc}
\theoremstyle{plain}
\newtheorem{theorem}{Theorem}[section]

\newtheorem{corollary}[theorem]{Corollary}

\newtheorem{prop}[theorem]{Proposition}

\newtheorem{lemma}[theorem]{Lemma}

\newtheorem*{theorema}{Theorem A}
\newtheorem*{theoremb}{Theorem B}
\newtheorem*{theoremc}{Theorem C}

\newtheorem{notation}[theorem]{Notation}
\theoremstyle{definition}
\newtheorem{definition}[theorem]{Definition}

\newtheorem{exmp}[theorem]{Example}
\theoremstyle{remark}

\newtheorem{remark}[theorem]{Remark}
\newtheorem{subsec}[theorem]{}

\swapnumbers
\newtheorem{ack}[theorem]{Acknowledgements}

\newenvironment{myeq}[1][]
{\stepcounter{theorem}\begin{equation}\tag{\thetheorem}{#1}}
{\end{equation}}

\newenvironment{mysubsection}[2][]
{\begin{subsec}\begin{upshape}\begin{bfseries}{#2.}
			\end{bfseries}{#1}}
		{\end{upshape}\end{subsec}}

\newcommand{\CC} {\mathbb C}

\newcommand{\QQ} {\mathbb Q}

\newcommand{\cA}{\mathcal A}
\newcommand{\cP}{\mathcal P}
\newcommand{\EE}{\mathcal E}
\newcommand{\II}{\mathcal I}
\def\sO{\mathscr{O}}

\def\u#1{\underline{#1}}
\def\sM{\mathscr{M}}
\def\sA{\mathscr{A}}

\def\sI{\mathscr{I}}
\def\cA{\mathcal{A}}

\def\cC{\mathcal{C}}

\def\cI{\mathcal{I}}

\def\ker{\text{ker}}
\def\DGA{\text{CDGA}}

\newcommand{\Vect}{\mbox{Vec}}

\newcommand{\beq} {\begin{equation}}
\newcommand{\eeq} {\end{equation}}

\newcommand{\Opn}{\OO_{C_{p^n}}}

\newcommand{\Fl}{\operatorname{Fl}}
\newcommand{\Top}{\operatorname{Top}}
\newcommand{\CDGA}{\mathbf{CDGA}}

\newcommand{\Ob}{\operatorname{Ob}}
\newcommand{\Mor}{\operatorname{Mor}}
\newcommand{\Lim}{\mbox{Lim}}

\usetikzlibrary{arrows}

\newcommand\Q{\mathbb{Q}}

\newcommand\C{\mathbb{C}}

\newcommand{\OO}{\mathcal{O}}
\newcommand{\MM}{\mathcal{M}}

\newcommand{\Gr}{\mathrm{Gr}}

\newcolumntype{x}[1]{>{\centering\arraybackslash}p{#1}}

\makeatletter
\@namedef{subjclassname@2020}{%
  \textup{2020} Mathematics Subject Classification}
\makeatother

\title[Formality of equivariant projective spaces]{Intrinsic Formality of Equivariant Projective Spaces}

\author[S. Basu]{Samik Basu}
\address{Stat Math Unit, Indian Statistical Institute, Kolkata 700108, India}
\email{samik.basu2@gmail.com; samikbasu@isical.ac.in}

\author[S. Thandar]{Soumyadip Thandar}
\address{Stat Math Unit, Indian Statistical Institute Kolkata 700108, India}
\email{stsoumyadip@gmail.com}


\begin{document}

\begin{abstract}
We discuss the formality of diagrams of algebras coming from equivariant projective spaces, Grassmannians, and flag manifolds. These algebras are level-wise polynomial algebras modulo a regular sequence, however, this does not automatically imply that they are intrinsically formal in the sense that any two commutative differential graded algebras with the same cohomology as the underlying algebra are quasi-isomorphic. We prove that the algebras arising from projective spaces, and complete flag manifolds are intrinsically formal for any finite group $G$, and those arising from Grassmannians and general flag manifolds are intrinsically formal for $C_{p^n}$. The latter is proved by a general result about the intrinsic formality of algebra diagrams over the orbit category of $C_{p^n}$ which are level-wise a polynomial algebra with even degree generators modulo a regular sequence. 
\end{abstract}

\maketitle

\hrulefill

\vspace{0.8em}

\tableofcontents
\section{Introduction}\label{section:intro}

One of the key concepts in homotopical algebra is how much of the homotopy type of a differential graded object is determined by its cohomology. The best possible scenario is when the cohomology entirely determines the homotopy type, and in this case, the object is called {\it formal}. In the context of commutative differential graded algebras ($\DGA$s), a $\DGA$ $C$ is said to be formal \cite{Sul77} if there is a zigzag of quasi-isomorphisms relating $C$ to its cohomology ring $H^\ast(C)$ with the $0$-differential. Analogous definitions may be written down for associative algebras, Lie algebras, coalgebras, and more general algebraic structures. Formality then becomes a key property of differential graded objects in these categories, and their properties have been studied in various contexts (\cite{DGMS75},\cite{Kon03},\cite{GM88}, \cite{Morgan78},  \cite{Tanre83}, \cite{Saleh17}, \cite{SuciuWang19}). 

The commutative differential graded algebras arise as the piecewise-linear de Rham complex $A_{PL}(X)$ (defined over $\Q$) associated to topological spaces $X$. It is proved by Sullivan \cite{Sul77} to be a complete invariant of the homotopy theory of simply connected spaces up to rational equivalences. Quillen \cite{Qui69} also constructed an algebraic model using Lie algebras, building a differential graded model for the homotopy groups of the loop space, which is a graded Lie algebra using the Whitehead product. A space $X$ is called {\it formal} if $A_{PL}(X)$ is formal in the category of $\DGA$s, and a space is called {\it coformal} if Quillen's Lie model is formal in the category of differential graded Lie algebras.  The remarkable result constructs a large collection of formal examples \cite{DGMS75} that compact K\"{a}hler manifolds are formal. Therefore, the complex projective spaces $\C P^n$, the Grassmannian $\Gr_d(\C^n)$ of $d$-planes in $\C^n$,  and the flag manifolds $\Fl_{d_1,d_2,\dots, d_r}(\C^n)$ of flags of $r$ nested subspaces of dimension $d_i$ of $\C^n$, are all examples of formal spaces. 

The cohomology algebra of complex projective spaces (and also Grassmannians and flag manifolds) satisfies a stronger condition: that they are intrinsically formal in the sense of Halperin and Stasheff \cite{HS79}. A graded algebra $A$ is said to be {\it intrinsically formal} if any two $\DGA$s with cohomology isomorphic to $A$ are quasi-isomorphic (see also \cite{Sul77}, \cite{FH82}, \cite{Lup90}). Another way of stating this is that every $\DGA$  with cohomology $A$ is formal. In this paper, we focus on the $G$-equivariant versions of these results.  

Let $\Top^G$ denote the category of $G$-spaces and $G$-equivariant maps. The weak equivalences are the maps that induce isomorphisms on the homotopy groups of the fixed points for all subgroups of $G$. There is an equivalence of homotopy theories between $\Top^G$ and $\Top^{\OO_G}$ (\cite{May1997}, \cite{ELM83}). In the rational case, the equivalence provides an algebraic model for unstable $G$-equivariant homotopy theory of simply connected spaces up to rational equivalences. For finite groups $G$ the model is $\CDGA^{\OO_G}$ \cite{GT82}. An algebraic model for $S^1$-equivariant rational homotopy theory was constructed in \cite{LS02}. 

We now restrict our attention to rational homotopy theory in the category $\Top^G$. The algebraic model for this category is $\CDGA^{\OO_G}$, and cohomology defines a functor from $\CDGA^{\OO_G}$ to $\mathbf{GrAlg}^{\OO_G}$. A diagram of commutative differential graded algebras $C$ in $\CDGA^{\OO_G}$ is said to be {\it equivariantly formal} if it is related by a zigzag of quasi-isomorphisms to the cohomology $H^\ast(C)$ (with $0$-differential). A diagram $A: \OO_G \to \mathbf{GrAlg}$ is said to be {\it equivariantly intrinsically formal} if any two $\DGA$s with cohomology diagram $A$ are quasi-isomorphic. These have been carefully studied for the group $C_p$ in \cite{santhanam2023equivariant}.

For finite groups $G$, Fine and Triantafillou \cite{FINE} have proved that K\"{a}hler manifolds with holomorphic $G$-action are equivariantly formal. In this case, one observes that for natural and interesting actions, fixed points have multiple components, each of which are simply connected. The definition of formality and intrinsic formality is then made by changing the diagram category from $\OO_G$ to $\OO_G\wr F_X$, which is a wreath construction on the connected components functor. We prove the following result.
\begin{theorema} Let $G$ be a finite group. \\
a) (Theorem \ref{eq-intr-form-CP}) Let $\C P(V)$ be the space of lines in a complex $G$-representation $V$. The cohomology algebra diagram $A_{\C P(V)}: \OO_G\wr F_{\C P(V)} \to \mathbf{GrAlg}$  is equivariantly intrinsically formal. \\
b) (Theorem \ref{flagintrformal}) Let $\Fl(V)$ be the space of complete flags in $V$. The cohomology algebra diagram $A_{\Fl(V)}: \OO_G\wr F_{\Fl(V)} \to \mathbf{GrAlg}$ is equivariantly intrinsically formal.
\end{theorema}

\vspace{0.2cm}

The key idea of Theorem A is that at each level, the algebra is of the form $\Q[x_1,\dots, x_k]/(f_1,\dots, f_k)$ where $\deg(x_j)$ is even and $f_j$ form a regular sequence. The minimal model for such an algebra is 
\[(\Lambda(x_1,\dots, x_k,y_1,\dots, y_k),d), \qquad \deg(y_j)=\deg(f_j)-1, \qquad d(x_j)=0, d(y_j)=f_j.\]
In the case of complex projective spaces $\C P(V)$ and the complete flag manifolds $\Fl(V)$, the minimal models assemble into a diagram of $\DGA$s. That is, there are diagrams 
\[M_{\C P(V)} : \OO_G \wr F_{\C P(V)} \to \CDGA, \qquad M_{\Fl(V)} : \OO_G\wr F_{\Fl(V)} \to \CDGA\]
and natural transformations
\[M_{\C P(V)} \implies A_{\C P(V)}, \qquad M_{\Fl(V)} \implies A_{\Fl(V)},\]
which are level-wise quasi-isomorphisms. The algebras $M_{\C P(V)}$ and $M_{\Fl(V)}$ are not necessarily injective as diagrams of vector spaces, so they are not necessarily minimal models. However, they are useful objects to map into general $\DGA$s, and we use them in the course of the proof. However, the same argument does not extend to Grassmannians and more general flag varieties. For these manifolds, we are only able to prove the intrinsic formality for $G=C_{p^n}$.
\begin{theoremb} (Theorem \ref{formgrass} and Theorem \ref{formflag})
 Let $V$ be a complex representation of $C_{p^n}$. The cohomology algebra diagrams 
\[A_{\Gr_d(V)}: \Opn\wr F_{\Gr_d(V)} \to \mathbf{GrAlg}_{\Q}, \qquad A_{\Fl_{d_1,\dots,d_r}(V)}: \Opn\wr F_{\Fl_{d_1,\dots, d_r}(V)} \to \mathbf{GrAlg}_{\Q},\]
 are equivariantly intrinsically formal.
\end{theoremb}

\vspace{0.2cm}

The proof of Theorem B exploits the fact that the cohomology algebra diagram is level-wise of the form of a free algebra modulo a regular sequence. The generators of the algebra are in even degrees, and the action by the Weyl group on each level is trivial. Finally, the shape of the orbit category of $C_{p^n}$ is crucially used to complete the proof. In fact, we prove a general result for groupoids over $\Opn$. 

\begin{theoremc} (Theorem \ref{regquotcpn})
Let $\EE$ be a finite, discrete groupoid over $\Opn$, and let $A\in \mathbf{GrAlg}^\EE$ be such that at each level \\
1) The value of the algebra is a free algebra modulo a regular sequence. \\
2) The degrees of the generators are even. \\
3) The action of the Weyl group is trivial. \\ 
Then, $A$ is intrinsically formal.
\end{theoremc}

\vspace{0.2cm}

The conclusion of Theorem C does not hold if the even degree assumption is dropped. We provide an example (Proposition \ref{prop:nonexamp}) of a non-intrinsically formal algebra over $\OO_{C_p}$ which is level-wise a free algebra modulo a regular sequence. 

\vspace{0.2cm}

\begin{notation} Throughout the document, we use the following notations.
\begin{itemize}
\item The abbreviation $\DGA$ stands for commutative differential graded algebras. $\mathbf{GrAlg}$ is the category of graded algebras over $\Q$, and $\mathbf{CDGA}$ is the category of $\DGA$s.  
\item $G$ is always a finite group. $\OO_G$ is the orbit category of $G$ whose objects are the transitive $G$-sets $G/H$ and the morphisms are the $G$-equivariant maps. 
\item The notations $Vec$ and $Vec_\Q$ stand for the category of rational vector spaces. 
\item $\operatorname{Top}$ is the category of topological spaces. $A_{PL}$ is the piecewise-linear de Rham functor from $\operatorname{Top}^{op}$ to the category  $\mathbf{CDGA}$. 
\item $\C P(V)$ is the space of lines in a complex representation $V$, with the induced $G$-action. $\Gr_d(V)$ is the Grassmannian of $d$-planes in $V$, with the induced $G$-action. $Fl(V)$ is the manifold of complete flags in $V$. For a partition $\sum_{j=1}^l d_j = k = \dim(V)$, $Fl_{d_1,\dots, d_l}(V)$ denotes the manifold of flags of vector spaces of dimension $d_j$. 
\item For a $G$-space $X$, the notation $\OO_G \wr F_X$ denotes the category of connected components of $X$ defined in \S \ref{diagconncomp}. The notation $A_X$ stands for the cohomology algebra diagram of $X$ : $A_X : \OO_G\wr F_X \to \mathbf{GrAlg}$.    
\end{itemize}
\end{notation}

\vspace*{0.2cm}

\begin{mysubsection}{Organization}
In \S \ref{diagDGA}, we discuss the relevant background on diagrams of commutative differential graded algebras indexed by a suitable finite category.  The diagram category associated to a (not necessarily connected) $G$-space is discussed in   \S \ref{diagconncomp}. The intrinsic formality of the cohomology algebra of an equivariant projective space is proved in \S \ref{projsp}, and that of an equivariant complete flag manifold is proved in \S \ref{compflag}. In \S \ref{eqintrformgen}, we prove Theorems B and C. We demonstrate an example of a regular quotient over $C_p$ which is not intrinsically formal in \S \ref{nonform}. 
\end{mysubsection}

\vspace*{0.2cm}

\begin{ack}
The first author would like to thank Daisuke Kishimoto, David Blanc, and Rekha Santhanam for useful conversations. The research of the first author was supported by ANRF grant ARG/2025/000434/MS.  The second author gratefully acknowledges the financial support provided by the National Board for Higher Mathematics (NBHM), through the NBHM Post-Doctoral Fellowship (Sanction Order No. $0204/17/2025/R\&D-II/13487)$.
\end{ack}

\vspace{0.2cm}

\noindent
{\bf AI declaration.} No AI was used in the preparation of this document.

\section{Diagrams of differential graded algebras}\label{diagDGA}
We analyze diagrams of commutative differential graded algebras ($\DGA$) in this section. The indexing category in question is typically the orbit category of a finite group $G$, or more generally a category over the orbit category with ``groupoid-like" fibres. The results in this section are adapted from the analogous results for the orbit category in \cite{GT82}. 
We restrict ourselves to finite groups $G$ and $\DGA$s over $\QQ$ throughout. 

\begin{definition}\label{defn:orbit}
Given a group $G$, the category of canonical orbits is the category whose objects are $G$-sets $G/H$ and morphisms are $ G$- maps between them. We denote this category by $\mathcal{O}_G$. 
\end{definition}

\vspace{0.2cm} 

Our interest is in categories which behave as groupoids over $\OO_G$. 
\begin{definition}[Groupoid over a category]\cite{CostenobleWaner1992} \label{defgpdover}
A groupoid over a small category $\mathcal{B}$ consists of a small category $\mathcal{C}$ and a functor $\phi:\mathcal{C}\longrightarrow\mathcal{B}$ satisfying the following properties:
\begin{enumerate}
    \item[(a)] For each object $b\in\mathcal{B}$, the fiber $\phi^{-1}(b)$ is a groupoid in the classical sense; that is, all morphisms in $\mathcal{C}$ covering an identity morphism   in $\mathcal{B}$ are isomorphisms.
    \item[(b)] \textbf{(Source-lifting)} For each object $y\in\mathcal{C}$    and each morphism $\alpha: a \to \phi(y)  $
    in $\mathcal{B}$, there exists a morphism    $ \beta:x\to y  $  in $\mathcal{C}$ such that $\phi(\beta)=\alpha$.
    \item[(c)] \textbf{(Divisibility)} For each pair of morphisms $ \alpha:x\to y $, $ \alpha':x'\to y$ in $\mathcal{C}$, and each morphism $ \beta:\phi(x)\to\phi(x')$ in $\mathcal{B}$ such that $\phi(\alpha)=\phi(\alpha')\circ\beta,$ there exists a morphism $\gamma:x\to x'$ in $\mathcal{C}$ such that  $\alpha=\alpha'\circ\gamma$ and $\phi(\gamma)=\beta.$
\end{enumerate}
A groupoid $\mathcal{C}$ over $\mathcal{B}$ has \emph{unique divisibility} if the morphism $\gamma$ asserted
to exist in {\rm (c)} is unique.
\end{definition}

\vspace{0.2cm}
\begin{remark}
    Throughout this article we consider groupoids $\cC$ over $\mathcal{O}_G$, where $G$ is a finite group. We also assume that the category $\mathcal{C}$ has finitely many objects, and that it is a {\it discrete groupoid} over $\OO_G$,  i.e., for every object $b$ of $\OO_G$, $\phi^{-1}(\operatorname{id}_b)$ is a groupoid with only identity self-maps, and also it has the unique divisibility property. Observe that the discreteness property implies that $\mbox{Mor}_{\cC}(c,d) \xrightarrow{\phi} \mbox{Mor}_{\OO_G}(\phi(c),\phi(d))$ is injective for all objects $c$ and $d$ in $\cC$.
\end{remark}

\vspace{0.2cm}

Let $\Phi:\mathcal{C}\to \mathcal{O}_G$ be a discrete groupoid. A \emph{diagram of $\DGA$s over $\mathcal{C}$} is a covariant functor from $\mathcal{C}$ to the category of cohomologically $1$-connected differential graded algebras. The category of such diagrams is denoted by $\DGA^\cC$. A \emph{dual rational coefficient system over $\mathcal{C}$} is a covariant functor from $\mathcal{C}$ to the category of graded rational vector spaces. The corresponding category is denoted by $Vec_{\mathcal{C}}^\ast$. In contrast, a \emph{rational coefficient system over $\mathcal{C}$} is a contravariant functor from $\mathcal{C}$ to the category of rational vector spaces. The corresponding category is denoted by $Vec_{\mathcal{C}}$.

\begin{definition}\label{defn:inj object}(Injective objects).    
An object $I$ in the category $Vec_{\cC}^\ast$ is said to be \textit{injective} if for every injective morphism $f:X\to Y$ and every morphism $g:X\to I$ 
 \begin{figure}[h]
     \centerline{
\xymatrix{
X \ar[d]_g\ar[r]^f& Y\ar@{-->}[dl]^{h} \\
I } }
\caption{$f$ is injective, $g$ is any morphism}
\label{fig:injec}
\end{figure}
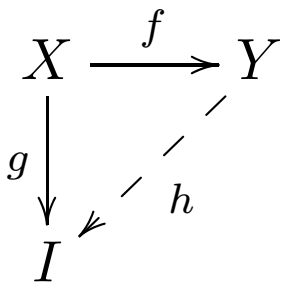
there exists a morphism $h:Y\to I$ such that $h\circ f=g$ (see \Cref{fig:injec}). 
\end{definition}

\vspace{0.2cm}

A diagram of $\DGA$s over $\mathcal{C}$ is called a \emph{system of $\DGA$s} if, when regarded as an object of $Vec_{\mathcal{C}}^\ast$, it is injective. The category of such diagrams is denoted by $\II(\DGA^{\cC})$.  If we take $\mathcal{C}=\mathcal{O}_G$, and $\Phi=id$, the above definitions agree with those in \cite{GT82,LS02}.

Let $X$ be a $G$-space such that for every subgroup $H \leq G$, the fixed point space $X^H$ is nonempty and simply connected. Then the cohomology diagram of $X$ (with zero differential) is $1$-connected, i.e., $H^1(X^H; \mathbb{Q}) = 0$ for all $H \leq G$. However, such a diagram need not be injective as a dual coefficient system. Nevertheless, every dual rational coefficient system admits an injective envelope. We now describe \cite[Prop. 7.34]{LS02}, the  embedding of a given dual rational coefficient system  $\u M$ into its injective envelope $\cI$. 

\begin{definition}\label{def:Vc}
Let $\phi:\mathcal C\to\mathcal O_G$ be a finite, discrete groupoid over the orbit category, and let $M:\mathcal C\longrightarrow\mathbf{Vec}_{\mathbb Q}$ be a dual coefficient system. For each object $c\in\mathcal C$, define
$$V_c:=\bigcap_{\substack{f:c\to d\\ f\text{ is not an isomorphism}}} \ker M(f) \subseteq M(c). $$
If there are no non-isomorphisms with source $c$, we set $V_c=M(c).$ This definition makes $V_c$ a $\mathbb Q[\operatorname{Aut}_{\mathcal C}(c)]$-module.
\end{definition}

\vspace{0.2cm}

 Since $\operatorname{Aut}_{\mathcal C}(c)$ is finite for every $c\in\mathcal C$,  $\mathbb Q[\operatorname{Aut}_{\mathcal C}(c)]$ is semisimple, and consequently every $\mathbb Q[\operatorname{Aut}_{\mathcal C}(c)]$-module is injective. For each object $c\in\mathcal C$, define the dual coefficient system $\underline V_c:\mathcal C\to\mathbf{Vec}_{\mathbb Q}$ by
\[\underline V_c(d):= \operatorname{Hom}_{\mathbb Q[\operatorname{Aut}_{\mathcal C}(c)]} \bigl(\mathbb Q[\operatorname{Mor}_{\mathcal C}(d,c)],V_c\bigr).\]
It follows from the adjunction
\[\operatorname{Hom}_{\mathbf{Vec}_{\mathcal C}^{*}}(M,\underline V_c)\cong\operatorname{Hom}_{\mathbb Q[\operatorname{Aut}_{\mathcal C}(c)]}\bigl(M(c),V_c\bigr)\]
that $\underline V_c$ is injective in $\mathbf{Vec}_{\mathcal C}^{*}$. Since $\mathcal C$ has finitely many isomorphism classes, the direct sum $\mathcal I=\bigoplus_{[c]\in\operatorname{Iso}(\mathcal C)}\underline V_c$ is finite and therefore injective.

\begin{prop}\label{prop:injective-characterization}
 Let $\phi:\mathcal C\to\mathcal O_G$ be a finite, discrete groupoid over the orbit category. A dual coefficient
system $M:\mathcal C\longrightarrow\mathbf{Vec}_{\mathbb Q}$ is injective if and only if it is of the form $M\cong
\bigoplus_{[c]\in\operatorname{Iso}(\mathcal C)}\underline{V}_c$ for some collection of $\mathbb Q[\operatorname{Aut}_{\mathcal C}(c)]$-modules $V_c$.
\end{prop}
\begin{proof}
The proof follows along the line of arguments used in \cite{GT82, LS02}.
\end{proof}

\vspace{0.2cm}

Fine and Triantafillou \cite{FINE} prove the existence of an \emph{injective envelope} for a diagram of $\DGA$s.

\begin{prop}\cite[Theorem 1]{FINE}\label{thm:fineee}
For a diagram of $\DGA$s $\sA$ over $\sO_G$, where $G$ is finite group, there is an injective system  of $\DGA$s  $\sI(\sA)$, called the injective envelope of $\sA$ along with an inclusion $i:\sA\to \sI(\sA)$ which is a quasi-isomorphism. 
\end{prop} 

\vspace{0.2cm}
The following injectivity criterion will be used throughout this document.  

\begin{prop}[Injectivity criterion]
\label{prop:limit-surjectivity}
Let $G$ be a finite group and let $\phi:\mathcal C\longrightarrow\mathcal O_G$ be a finite, discrete groupoid over the orbit category. Then $A\in\mathrm{Vec}_{\mathcal C}^{*}.$ is an injective object in $\mathrm{Vec}_{\mathcal C}^{*}$ if and only if for every object $c\in\mathcal C$ the canonical map
$$ A(c)\longrightarrow \varprojlim_{\substack{c\to d\\ \phi(d)=G/K, \\ K\supset H }} A(d) $$
is surjective.
\end{prop}

\vspace{0.2cm}

The proof of Proposition \ref{prop:limit-surjectivity} requires the following result. 

\begin{lemma}\label{lemma-key}
Let $\phi: \cC \to \OO_G$ be as above.  Then for objects $c$ and $x$ of $\cC$ with $\phi(c)=G/H$, 
\[\varinjlim_{\substack{ c\to d\\ \phi(d)=G/K, \\ K\supset H}} \mbox{Mor}_\cC(d,x) \longrightarrow \mbox{Mor}_\cC(c,x)\]
is injective.
\end{lemma}

\begin{proof}
As the functor $\phi$ is injective on morphisms, it suffices to prove the result for $\cC=\OO_G$. In this case, $c=G/H$, $x=G/L$, and the map in question is 
\[ \underset{K \supset H}{\bigcup} (G/L)^K \longrightarrow (G/L)^H.\]
This is clearly injective. 
\end{proof}

\vspace{0.2cm}

\emph{Proof of Proposition \ref{prop:limit-surjectivity}.}
 Suppose first that $A$ is injective. The standard decomposition of injective objects gives $ A \cong
\substack{\bigoplus \\ \tiny {[z]\in\operatorname{Ob}(\mathcal C)/\cong}} \underline{V_z},$ where $V_z$ is a rational $\mathbb Q[\operatorname{Aut}_{\mathcal C}(z)]$-module and
\[\underline{V_z}(c)=\operatorname{Hom}_{\mathbb Q[\operatorname{Aut}_{\mathcal C}(z)]} \left( \mathbb Q[\operatorname{Mor}_{\mathcal C}(c,z)], V_z\right).\]
Here $\operatorname{Aut}_{\mathcal C}(z)$ acts on $\operatorname{Mor}_{\mathcal C}(c,z)$ by postcomposition. Since there are finitely many isomorphism classes of objects, it suffices to prove the desired surjectivity for a single summand. Thus we may assume $A=\underline{V_z} $ for some object $z\in\mathcal C$. Fix an object $c\in\mathcal C$ with $\phi(c)=G/H$.  By Lemma \ref{lemma-key}, applied to the object $z$, the map
\[\varinjlim_{\substack{ c\to d\\ \phi(d)=G/K, \\ K\supset H}} \mbox{Mor}_\cC(d,z) \longrightarrow \mbox{Mor}_\cC(c,z)\]
is injective. 

As $\mathbb Q[\operatorname{Aut}_{\mathcal C}(z)]$ is semisimple, applying $\operatorname{Hom}_{\mathbb Q[\operatorname{Aut}_{\mathcal C}(z)]}(-,V_z) $ to the above inclusion gives a surjection
\[\xymatrix{
\operatorname{Hom}_{\mathbb Q[\operatorname{Aut}_{\cC}(z)]}(\mathbb Q[\operatorname{Mor}_{\cC}(c,z)],V_z)  \ar[r] 
& \operatorname{Hom}_{\mathbb Q[\operatorname{Aut}_{\cC}(z)]}(\underset{ \substack{ c\to d\\ \phi(d)=G/K, \\ K\supset H}}{\varinjlim} \mathbb Q[\operatorname{Mor}_{\cC}(d,z)], V_z ) \ar[d]^-{\cong}\\
&  \underset{ \substack{ c\to d\\ \phi(d)=G/K, \\ K\supset H}}{\varprojlim}\operatorname{Hom}_{\mathbb Q[\operatorname{Aut}_{\cC}(z)]}( \mathbb Q[\operatorname{Mor}_{\cC}(d,z)], V_z ) . }\]

Conversely, suppose that the canonical map $A(c)\to \underset{c\to d}{\varprojlim} A(d)$ is surjective for every object $c$ where the inverse limit is taken over $\phi(d)=G/K$ with $K\neq H$. It follows using a similar argument from \cite[Proposition 8.37]{LS02} that $A$ is injective. This completes the proof.
\qed

\vspace{0.2cm}

As a corollary, we have the following. 

\begin{prop}[Injectivity criterion]
Let $A$ be a dual rational coefficient system. Then $A$ is an injective object in the category $\text{Vec}^*_{\OO_G}$ if and only if for every subgroup $H \le G$, the canonical map
\[A(G/H) \longrightarrow \varprojlim_{K \supseteq H} A(G/K),\]
induced by the structure maps of $A$, is surjective.   
\end{prop}

\section{The category of connected components} \label{diagconncomp}
In this article, the underlying equivariant spaces are not necessarily $G$-connected. Therefore, to understand their rational homotopy theory, we consider a wreath product of $\OO_G$ with the functor $\pi_0$. We apply the setup of \S \ref{diagDGA} to this category to understand the formality of the relevant CDGAs.

\begin{definition}[Wreath product  construction]\cite[Chapter IX]{GoerssJardine2009}\label{defn:wreth}
Let $\mathcal C$ be a category and let
\[F:\mathcal C^{op}\longrightarrow \mathbf{Set}\]
be a functor. The category $\mathcal C \wr F$ is defined as follows.\\
\textbf{Objects.} Objects are pairs $(c,\alpha)$ where $c\in\mathrm{Ob}(\mathcal C)$ and $\alpha\in F(c)$. \\
\textbf{Morphisms.}
A morphism $(c,\alpha)\xrightarrow{f}(d,\beta)$ is a morphism $f:c\to d$ in $\mathcal C$ such that $F(f)(\beta)=\alpha.$ 
\end{definition}

\vspace{0.2cm}

\begin{exmp}[Category of connected components]\label{Def: disconnected orbit cat}
Let $G$ be a finite group and let $X$ be a $G$-space with the property that for every subgroup $H$ of $G$, each component of $X^H$ is simply connected. The functor $F_X : \OO_G^{op} \to \mathbf{Set}$ is given by $F_X(G/H) = \pi_0(X^H)$. The category $\OO_G\wr F_X$ is called the {\it orbit category of connected components} associated to the $G$-space $X$. 
\end{exmp}

\vspace{0.2cm}

In light of \cite{ELM83}, since $\mathcal O_G \wr F_X$ is a small category, applying the usual arguments, we have the following.
\begin{theorem}\cite[Theorem 1]{ELM83}
The homotopy category of $G$-spaces whose fixed-point components are indexed by $\mathcal O_G \wr F_X$ 
is equivalent to the homotopy category of contravariant diagrams over $(\mathcal O_G \wr F_X)^{\mathrm{op}}$.
\end{theorem}

\vspace{0.2cm}

\begin{exmp}
Let $G$ be a finite group, and let $X$ and $Y$ be $G$-spaces. The space of $G$-equivariant maps from $X$ to $Y$ can be decomposed as a disjoint union over functions between the component sets:
\[\mathrm{Map}^G(X,Y) \;\simeq\; \bigsqcup_{\phi \colon \pi_0(X) \to \pi_0(Y)} \mathrm{Map}^G_\phi(X,Y),\]
where $\phi$ runs over all \emph{set maps} from $\pi_0(X)$ to $\pi_0(Y)$. Here, for a given $\phi$, the subspace $\mathrm{Map}^G_\phi(X,Y)$ consists of all $G$-equivariant maps $f: X \longrightarrow Y$ such that for every $H \le G$ and every component $\alpha \in \pi_0(X^H)$, the image $f(\alpha)$ is contained in the component $\phi(\alpha) \in \pi_0(Y^H)$. 
\end{exmp}

\vspace{0.2cm}

\begin{notation}
We write $\mathbf{CDGA}^{\mathcal O_G \wr F_X}$ for the category of covariant CDGA-valued diagrams on $\mathcal O_G \wr F_X$ and natural transformations.
\end{notation}

\vspace{0.2cm}

\begin{mysubsection}{Induced functors}
Let $X$ and $Y$ be $G$-spaces as in Example \ref{Def: disconnected orbit cat}, and let $f : X \longrightarrow Y$ be a $G$-equivariant map. The map $f$ induces a functor
\[f_* \colon \mathcal{O}_G \wr F_X \longrightarrow \mathcal{O}_G \wr F_Y\]
defined as:
\begin{enumerate}
    \item \textbf{On objects:} For $(G/H, \alpha) \in \mathcal{O}_G \wr F_X$, define
    \[    f_*(G/H, \alpha) := (G/H, f_*(\alpha)) \in \mathcal{O}_G \wr F_Y,\]
    where $f_*(\alpha) \in \pi_0(Y^H)$ is the connected component containing $f(\alpha)$. 

    \item \textbf{On morphisms:} For a morphism $(\phi \colon G/H \to G/K, \alpha \mapsto \beta)$ in $\mathcal{O}_G \wr F_X$, define
    \[    f_* (\phi, \alpha \mapsto \beta) := (\phi \colon G/H \to G/K, f_*(\alpha) \mapsto f_*(\beta)) \in \mathcal{O}_G \wr F_Y.\]
\end{enumerate}
\end{mysubsection}

\vspace{0.2cm}

\begin{mysubsection}{Compatibility with $A_{PL}$}
The piecewise-linear de Rham functor
\[A_{PL} \colon \mathrm{Top}^{op} \longrightarrow \mathbf{CDGA}\]
induces a natural transformation of diagrams of CDGAs:
\[f^* \colon A_{PL}((Y)^{(-)}) \circ f_* \;\longrightarrow\; A_{PL}((X)^{(-)}),\]
for maps $f:X\to Y$. Therefore for $G$-spaces $X$ and $Y$, for each object $(G/H, \alpha) \in \mathcal{O}_G \wr F_X$:
\[f^* \colon A_{PL}((Y)^H_{f_*(\alpha)}) \longrightarrow A_{PL}((X)^H_\alpha).\]
These are consistent with the decomposition
  \[  \mathrm{Map}^G(X,Y) \simeq \bigsqcup_{\phi:\pi_0(X) \to \pi_0(Y)} \mathrm{Map}^G_\phi(X,Y).\]
In short, a $G$-map $f:X\to Y$ gives:
\[\boxed{f: X \to Y \implies f_* : \mathcal{O}_G \wr F_X \to \mathcal{O}_G \wr F_Y, \quad f^*: A_{PL}((Y)^H_{f_*(\alpha)}) \to A_{PL}((X)^H_\alpha)}\]
This construction is fully compatible with the disconnected diagrammatic structure of $A_{PL}$.
\end{mysubsection}

\vspace{0.2cm}

\begin{definition}[Formality of a diagram of CDGAs]
A diagram $A_\bullet : \mathcal O_G \wr F_X \to \mathbf{CDGA}_\mathbb{Q}$ is \emph{formal} if there exists a zigzag of natural quasi-isomorphisms of diagrams
\[A_\bullet \;\stackrel{\sim}{\longleftarrow}\; \cdots \;\stackrel{\sim}{\longrightarrow}\; H_\bullet,\]
where $H_\bullet$ is defined as the following $CDGA$s with zero differential.
\[H_\bullet : \mathcal O_G \wr F_X \longrightarrow \mathbf{GrAlg}_\mathbb{Q}, \quad (G/H,\alpha) \mapsto H^*(A_\bullet(G/H,\alpha)),\]
\end{definition}

\vspace{0.2cm}

\begin{definition}[Equivariantly formal space]
Let $X$ be a $G$-space such that every fixed point set has all path components simply connected, and consider the diagram of CDGAs
\[A_\bullet(X) \colon \mathcal{O}_G \wr F_X \longrightarrow \mathbf{CDGA}_\mathbb{Q}, \qquad (G/H,\alpha) \mapsto A_{PL}((X^H)_\alpha),\]
where $(X^H)_\alpha$ denotes the connected component of the $H$-fixed points labeled by $\alpha$. We say that $X$ is \emph{equivariantly formal} (over $\mathbb{Q}$) if $A_\bullet(X)$ is formal. 
\end{definition}

\vspace{0.2cm}

\begin{definition}[Intrinsic formality]
Let 
\[A_\bullet : \mathcal O_G \wr F_X \longrightarrow \mathbf{GrAlg}_\mathbb{Q}\] 
be a diagram of graded algebras. We say that $A_\bullet$ is \emph{intrinsically formal} if for any two diagrams of CDGAs
\[B_\bullet,\, C_\bullet : \mathcal O_G \wr F_X \longrightarrow \mathbf{CDGA}_\mathbb{Q}\]
satisfying
\[H^*(B_\bullet(G/H,\alpha)) \cong H^*(C_\bullet(G/H,\alpha)) \cong A_\bullet(G/H,\alpha)
\quad \text{for all objects } (G/H,\alpha),\]
are quasi-isomorphic.
\end{definition}

\vspace{0.2cm}

\begin{definition}
Let $\mathcal O_G \wr F_X$ be as above. Define:
\begin{enumerate}
    \item $\mathbf{SS}_\mathbb{Q}^{(\mathcal O_G \wr F_X)^{\mathrm{op}}}$ to be the category of  simplicial diagrams over $(\mathcal O_G \wr F_X)^{\mathrm{op}}$, whose objects are level-wise simply connected. The equivalences are isomorphisms on rational homotopy groups.
    \item $\mathbf{CDGA}^{\mathcal O_G \wr F_X}_0$ to be the full subcategory of $\mathbf{CDGA}^{\mathcal O_G \wr F_X}$ consisting of fibrant diagrams whose entries are cohomologically 1-connected and finitely generated.
\end{enumerate}
\end{definition}

Using a similar argument as in the proof of \cite{LS08}, one has the following. 
\begin{theorem} \cite[Theorem 5.6]{LS08}
The categories 
\[
\mathbf{SS}_\mathbb{Q}^{(\mathcal O_G \wr F_X)^{\mathrm{op}}} 
\quad\text{and}\quad 
\mathbf{CDGA}^{\mathcal O_G \wr F_X}_0
\] 
are Quillen equivalent.
\end{theorem}

\section{Equivariant projective spaces}\label{projsp}
In this section, we prove that the cohomology algebra diagram of equivariant projective spaces is intrinsically formal. The equivariant projective spaces considered here are $\C P(V)$, the projective space comprising lines in a finite-dimensional complex representation $V$ over a finite group $G$. 

Let $H \le G$ be a subgroup, and denote by $i_H \colon H \hookrightarrow G$ the inclusion. The restricted representation is $i_H^* V = V|_H$. Decompose $i_H^*V$ into irreducible complex $H$-representations: $i_H^* V= \bigoplus_i m_i f_i \;\oplus\;\bigoplus_j r_j g_j, $
where
\begin{itemize}
  \item each $f_i$ is a one-dimensional irreducible $H$-representation,
  \item each $g_j$ is an irreducible $H$-representation with $\dim_{\mathbb{C}} g_j > 1$,
  \item the $f_i$ are pairwise non-isomorphic.
\end{itemize}

A point of $\mathbb{C}P(V)$ is a complex line $l \subset V$. Such a point is fixed by $H$ if and only if $l$ is an $H$-invariant subspace. Since $l$ is one-dimensional, this is equivalent to $l$ being a one-dimensional representation of $H$. Hence only the one-dimensional summands of $i_H^*V$ contribute to the fixed-point set.

For each $i$, the summand $m_i f_i \cong f_i \otimes \mathbb{C}^{m_i}$, and we have,
\[\mathbb{C}P(m_i f_i)^H \;\cong\; \mathbb{C}P^{\,m_i-1}.\]
Irreducible summands of dimension $>1$ contribute no fixed points. Therefore,
\begin{prop}
    \cite[Proposition 4.5]{basu2026rationalstablehomotopytype}
\[(\mathbb{C}P(V))^H \;\simeq\; \coprod_i \mathbb{C}P^{\,m_i-1}. \]
\end{prop}

Each projective space $\mathbb{C}P^{m_i-1}$ is connected, and different one-dimensional representations $f_i$ give rise to disjoint components. Consequently,
\[\pi_0\bigl((\mathbb{C}P(V))^H\bigr) \;\cong\; \{\text{one-dimensional irreducible $H$-representations occurring in } i_H^*V\}. \]

\begin{mysubsection}{Cohomology diagram of $\mathbb{C}P(V)$}
We now describe the cohomology algebra diagram associated to $\mathbb{C}P(V)$. Let $\mathcal O_G \wr F_{\C P(V)}$ denote the orbit category (see \Cref{Def: disconnected orbit cat}) of $\mathbb{C}P(V)$. We denote the \emph{cohomology diagram of $\mathbb{C}P(V)$} by $A_{\mathbb{C}P(V)}$ which is an element of $\mathbf{CDGA}^{\mathcal O_G \wr F_{\C P(V)}}$ and hence a functor
\[A_{\mathbb{C}P(V)} \colon \mathcal O_G \wr F_{\C P(V)}\longrightarrow \mathbf{GrAlg}_\mathbb{Q}, \]
defined as follows.

\vspace{0.2cm}

\textit{On objects:} Let $(G/H,\alpha)$ be an object of $\mathcal O_G \wr F_{\C P(V)}$. Then $\alpha$ corresponds to a one-dimensional irreducible
$H$-representation $f_\alpha$ occurring in $i_H^*V$ with multiplicity $m_\alpha$. The corresponding connected component of the fixed-point space is $
(\mathbb{C}P(V))^H_\alpha \;\cong\; \mathbb{C}P^{\,m_\alpha-1}$. We define
\[A_{\mathbb{C}P(V)}(G/H,\alpha) := H^*\bigl((\mathbb{C}P(V))^H_\alpha;\mathbb{Q}\bigr) \;\cong\; \mathbb{Q}[x_\alpha]/(x_\alpha^{m_\alpha}), \qquad |x_\alpha|=2, \]
with zero differential.

\vspace{0.2cm}

\textit{On morphisms:} Let
\[(G/H,\alpha)\xrightarrow{f}(G/K,\beta)\]
be a morphism in $\mathcal O_G \wr F_{\C P(V)}$. The induced map on fixed-point components
\[f^*\colon (\mathbb{C}P(V))^K_\beta \longrightarrow (\mathbb{C}P(V))^H_\alpha\]
gives a morphism of graded algebras
\[A_{\mathbb{C}P(V)}(f)\colon A_{\mathbb{C}P(V)}(G/H,\alpha) \longrightarrow A_{\mathbb{C}P(V)}(G/K,\beta). \]
Under the identifications above, this map is determined by $A_{\mathbb{C}P(V)}(f)(x_\alpha)=x_\beta,$ and hence
\[A_{\mathbb{C}P(V)}(f)(x_\alpha^k)=x_\beta^k \quad \text{for } 0\le k\le m_\beta-1,\]
with higher powers mapping to zero for degree reasons. Thus $A_{\mathbb{C}P(V)}$ is a diagram of truncated polynomial algebras, with one generator in degree $2$ at each object and truncation determined by the multiplicity of the corresponding one-dimensional representation. Note that the Weyl group
\[W_G(H)_\alpha \;:=\; \bigl\{ \,w \in N_G(H)/H \ \big|\ w \cdot \alpha = \alpha \,\bigr\} \]
which is a subgroup of $W_G(H)$ acts on the fixed point component $(\mathbb{C}P(V))^H_\alpha$. We observe that as the action sends $x_\alpha$ to itself, the action of this group on $A_{\C P(V)}(G/H,\alpha)$ is trivial. 
\end{mysubsection}

\vspace{0.2cm}

\begin{mysubsection}{A model for $A_{\mathbb{C}P(V)}$}
We construct a $\DGA$ model 
\[ M_{\mathbb{C}P(V)} \colon \mathcal O_G \wr F_{\C P(V)} \longrightarrow \mathbf{CDGA}\] 
for the functor 
\[ A_{\mathbb{C}P(V)} \colon \mathcal O_G \wr F_{\C P(V)} \longrightarrow \mathbf{GrAlg}_\mathbb{Q}. \] 
This model is not injective, but we will show that it possesses a quasi-isomorphism to any injective CDGA model for $A_{\C P(V)}$.

\vspace{0.2cm}

\textit{On objects:} For an object $(G/H,\alpha)$, let $m_\alpha$ denote the multiplicity of the corresponding one-dimensional $H$-representation in $i_H^*V$, here $i_H:H\to G$ is the inclusion. Define 
\[M_{\mathbb{C}P(V)}(G/H,\alpha):= \bigl(\Lambda(x_\alpha,y_\alpha),d\bigr),\]
where
\[|x_\alpha|=2, \qquad |y_\alpha|=2m_\alpha-1, \qquad dx_\alpha=0, \qquad dy_\alpha=x_\alpha^{m_\alpha}. \]

\vspace{0.2cm}

\textit{On morphisms:} Let
\[ (G/H,\alpha)\xrightarrow{f}(G/K,\beta) \]
be a morphism in $\mathcal O_G \wr F_{\C P(V)}$. Define
\[M_{\mathbb{C}P(V)}(f)\colon (\Lambda(x_\alpha,y_\alpha),d) \longrightarrow (\Lambda(x_\beta,y_\beta),d) \]
by
$$M(f)(x_\alpha)=x_\beta, \qquad M(f)(y_\alpha)= \begin{cases}
y_\beta & \text{if } m_\alpha=m_\beta,\\
y_{\beta}x_{\beta}^{m_{\alpha}-m_{\beta}}       & \text{if } m_\alpha>m_\beta.
\end{cases}. $$
Note that the formulas also imply that the action of $W_G(H)_\alpha$ on $M_{\C P(V)}(G/H,\alpha)$ fixes both $x_\alpha$ and $y_\alpha$.

\vspace{0.2cm}

There is a natural quasi-isomorphism $\rho: M_{\mathbb{C}P(V)} \to A_{\mathbb{C}P(V)}$ via the formula 
$$\rho_\alpha : (\wedge(x_\alpha ,y_\alpha),dx_\alpha=0,dy_\alpha=x_\alpha^{m_\alpha}) \to \mathbb{Q}(x_\alpha)/\langle x_\alpha^{m_\alpha}\rangle $$ 
sending $x_\alpha\mapsto x_\alpha$ and $y_\alpha\mapsto 0$.

\begin{remark}
    Note that $\rho: M_{\mathbb{C}P(V)} \to A_{\mathbb{C}P(V)}$ is a model for $A_{\mathbb{C}P(V)}$. However, it is not the minimal model in the sense of \cite{GT82, LS02} since $M_{\mathbb{C}P(V)}\in \mathbf{CDGA}^{\mathcal O_G \wr F_X}$ is not injective. 
\end{remark}

\end{mysubsection}

\vspace{0.2cm}

\begin{mysubsection}{Equivariant intrinsic formality of $A_{\C P(V)}$}
We prove the equivariant intrinsic formality of $A_{\C P(V)}$ by considering the following situation. Let $ C \in \mathbf{CDGA}^{\mathcal O_G \wr F_{\mathbb{C} P(V)}}$ be an injective diagram of CDGAs satisfying the following conditions:
\begin{enumerate}
  \item For every object $(G/H,\alpha)$, the CDGA $C(G/H,\alpha)$ is connected   and of finite type.
  
  \item There is an isomorphism of graded algebra diagrams $  H^*(C) \cong A_{\mathbb{C}P(V)}.   $
\end{enumerate}
\end{mysubsection}

We show that there is a quasi-isomorphism $M_{\C P(V)}\to C$. 

\begin{prop}\label{prop:intrinCP}
    Suppose $C$ satisfies the above hypothesis. Then there exists a natural transformation
\[\Phi \colon M_{\mathbb{C}P(V)} \longrightarrow C \]
such that for every object $(G/H,\alpha)$, the map
  \[  \Phi_{(G/H,\alpha)} \colon   M_{\mathbb{C}P(V)}(G/H,\alpha)   \longrightarrow   C(G/H,\alpha)   \]
  is a quasi-isomorphism of $\DGA$s.
\end{prop}

\vspace{0.2cm}

Proposition \ref{prop:intrinCP} now implies that the cohomology algebra of equivariant projective spaces is intrinsically formal.  
\begin{theorem} \label{eq-intr-form-CP}
    The cohomology algebra $A_{\CC P(V)}$ of equivariant projective space is intrinsically formal.
\end{theorem}

\vspace{0.2cm}

We now proceed towards the proof of Proposition \ref{prop:intrinCP}. The following result is useful in the course of the proof.
\begin{prop}\label{prop:pullback}
Let
\[
\begin{tikzcd}
P \arrow[r,"p_A"] \arrow[d,"p_B"'] & A \arrow[d,"f"] \\
B \arrow[r,"g"'] & D
\end{tikzcd}
\]
be a pullback square of $\DGA$s. Assume that the maps $f:A\to D$, $g:B\to D $ are surjective as chain maps, and that the induced maps $H^k(A)\to H^k(D)$, $H^k(B)\to H^k(D)$ are surjective for every $k$. Then the canonical map
\[H^*(P) \longrightarrow H^*(A)\times_{H^*(D)}H^*(B) \]
is an isomorphism. Consequently, the maps $p_A:P\to A$, $p_B:P\to B$ induce surjections $H^*(P)\to H^*(A)$, and $H^*(P)\to H^*(B)$.
\end{prop}

\begin{proof}
Since $P$ is the pullback of $f$ and $g$, it follows from the fact that $f$ and $g$ are surjective that $p_A:P\to A$ and $p_B:P\to  B$ are surjective chain maps, and $\ker(p_A)\cong\ker(g)$, $\ker(p_B)\cong\ker(f)$. Consider the commutative diagram of short exact sequences of cochain complexes
\[
\begin{tikzcd}
0 \arrow[r] & \ker(g) \arrow[r] \arrow[d,"\cong"] & P \arrow[r,"p_A"] \arrow[d,"p_B"] & A \arrow[r] \arrow[d,"f"] &0 \\
0 \arrow[r] & \ker(g) \arrow[r] & B \arrow[r,"g"] & D \arrow[r] & 0 .
\end{tikzcd}
\]

Passing to cohomology yields a morphism of long exact sequences. Since $ H^*(g):H^*(B)\longrightarrow H^*(D) $ is surjective, every connecting homomorphism in the lower long exact sequence vanishes. By naturality, the connecting homomorphisms in the upper long exact sequence also vanish. Hence, for every $n$, the upper and lower long exact sequences split into short exact sequences
\[0 \to H^n(\ker g) \to H^n(P) \to H^n(A) \to 0 , \quad \mbox{and } \quad 0 \to H^n(\ker g) \to H^n(B) \to H^n(D) \to 0.\]
By exactness, $H^n(\ker g) \cong \ker\!\left(H^n(B)\longrightarrow H^n(D)\right). $ Since $H^n(g)$ is surjective, the projection $H^n(A)\times_{H^n(D)}H^n(B)
\to H^n(A) $ is also surjective, and its kernel is $\cong H^n(\ker g)$. Thus there is a short exact sequence
\[0 \longrightarrow H^n(\ker g) \longrightarrow H^n(A)\times_{H^n(D)}H^n(B) \longrightarrow H^n(A) \longrightarrow 0.\]
In the  commutative diagram
\[
\begin{tikzcd}
0 \arrow[r] & H^n(\ker g) \arrow[r] \arrow[d,"\mathrm{id}"] & H^n(P) \arrow[r] \arrow[d] & H^n(A) \arrow[r] \arrow[d,"\mathrm{id}"] & 0 \\
0 \arrow[r] & H^n(\ker g) \arrow[r] & H^n(A)\times_{H^n(D)}H^n(B) \arrow[r] & H^n(A) \arrow[r] & 0 ,
\end{tikzcd}
\]
the left and right vertical maps are isomorphisms. Hence, $ H^*(P) \cong H^*(A)\times_{H^*(D)}H^*(B).$
\end{proof}

\vspace{0.2cm}

We now apply Proposition \ref{prop:pullback} to deduce the following corollary.  
\begin{corollary}\label{cor:limit-injective}
Let $C\in \mathbf{CDGA}^{\mathcal O_G\wr F_{\C P(V)}}$ be an injective diagram satisfying the hypotheses of Proposition~\ref{prop:intrinCP}. Then the canonical map 
\[H^*\!\left(\varprojlim C\right) \longrightarrow \varprojlim H^*(C) \]
is an isomorphism.
\end{corollary}

\begin{proof}
Since the indexing category \(\mathcal O_G\wr F_{\C P(V)}\)
is finite, the inverse limit of $C$ can be computed by a finite sequence of pullbacks. At the initial stage, the hypotheses of Proposition \ref{prop:pullback} are satisfied because every structure map of $C$ is surjective as a chain map and induces a surjection on cohomology. Hence the proposition identifies the cohomology of the pullback with the pullback of the corresponding cohomology algebras. Moreover, Proposition \ref{prop:pullback} shows that the projection maps
from the pullback are again surjective as chain maps and induce surjections on cohomology. Therefore, the hypotheses of Proposition \ref{prop:pullback} are preserved at each successive pullback. An induction on the number of pullbacks yields an isomorphism
\[H^*\!\left(\varprojlim C\right) \cong \varprojlim H^*(C), \]
which is precisely the canonical map.
\end{proof}

\vspace{0.2cm}

\begin{figure}[h!]
    \centering
    \begin{tikzcd}[column sep=.7em, row sep=.5em]
        && M(G/e,*) \arrow[dl] \arrow[d] \arrow[dr] && \\
& M(G/L_1,\cdot) \arrow[dl] \arrow[dr] & \cdots & M(G/L_2,\cdot) \arrow[dl] \arrow[dr] & \\
M(G/K_1,\cdot) \arrow[dr] & \cdots & M(G/K_2,\cdot) \arrow[dl] \arrow[dr] & \cdots & M(G/K_3,\cdot) \arrow[dl] \\
& M(G/H_1,\cdot) \arrow[dr] && M(G/H_2,\cdot) \arrow[dl] & \\
&& \vdots && \\
&& M(G/G,.) &&\\
&& C(G/e,*) \arrow[dl] \arrow[d] \arrow[dr] && \\
& C(G/L_1,\cdot) \arrow[dl] \arrow[dr] & \cdots & C(G/L_2,\cdot) \arrow[dl] \arrow[dr] & \\
C(G/K_1,\cdot) \arrow[dr] & \cdots & C(G/K_2,\cdot) \arrow[dl] \arrow[dr] & \cdots & C(G/K_3,\cdot) \arrow[dl] \\
& C(G/H_1,\cdot) \arrow[dr] && C(G/H_2,\cdot) \arrow[dl] & \\
&& \vdots && \\
&& C(G/G,.) &&\\
&&&{}
\arrow[bend left=60,swap, red, from=1-3, to=7-3]
\arrow[red,from=3-1, to=9-1]
\arrow[red, from=3-5, to=9-5]
\arrow[bend right=30,swap,red, from=2-2, to=8-2]
\arrow[bend right=30,swap,red, from=4-2, to=10-2]
\arrow[bend left=30,swap,red, from=2-4, to=8-4]
\arrow[bend left=30,swap,red, from=4-4, to=10-4]
\arrow[bend right=30,swap,red, from=3-3, to=9-3]
\arrow[bend left=30,swap,red, from=6-3, to=12-3]
\end{tikzcd}
    \caption{This figure corresponds to the map of diagrams $\Phi:M\to C$ (where the diagram of $M$ is at top and the diagram of $C$ is at the bottom). The red arrows are maps $\Phi$ (level-wise) which we shall build inductively from bottom to top.}
    \label{fig:placeholder}
\end{figure}
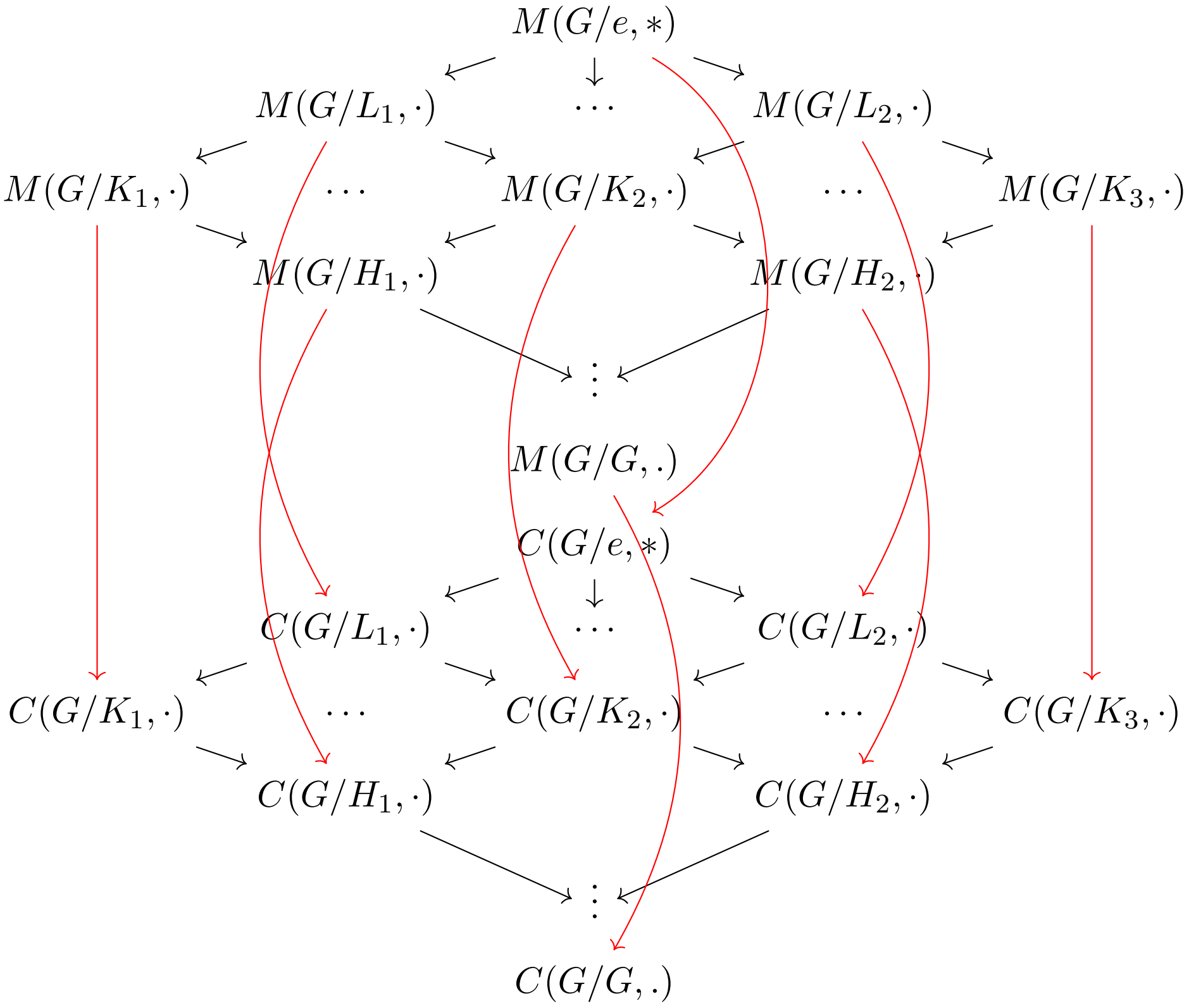

\emph{Proof of Proposition \ref{prop:intrinCP}}. 
We construct a natural transformation $ \Phi \colon M_{\mathbb{C}P(V)} \;\Longrightarrow\; C.$ Note that $M_{\C P(V)}(G/H,\alpha)$ is of the form $(\Lambda(x_\alpha, y_\alpha),d)$. We first define $\Phi(x_\alpha)$ by making a choice at the $G/e$-level, and then we define $\Phi(y_\alpha)$ by induction over conjugacy classes of subgroups of $G$, ordered by reverse inclusion (equivalently, by increasing size of subgroups) (see \Cref{fig:placeholder}). 

\emph{Definition on $x_\alpha$:} Let $M_{\mathbb{C}P(V)}(G/e,*)= (\Lambda(x_*,y_*),d),$ where $\deg x_*=2$ and $dx_*=0$. Choose a cocycle $ t\in C^2(G/e,*) $ representing the cohomology class corresponding to the generator 
\[x_* \in A_{\mathbb{C}P(V)}(G/e,*) \cong H^2(C(G/e,*)).\]
We also assume $t$ is fixed under the $G$-action by averaging it over $G$ if necessary. Now define $\Phi_{(G/e,*)}(x_*):=t$ and $ \Phi_{(G/H,\alpha)}(x_\alpha)
:= C(i_{H,\alpha})(t)$, which we define as $t_\alpha$. This definition of $\Phi$ is forced by naturality. It follows that each of the $C(i_{(G/H,\alpha)})(t)$ are fixed under the Weyl group action, and we notice that the map $\Phi$ thus defined on the degree $2$-level is a natural transformation. It remains to define $\Phi$ on the $y_\alpha$ suitably. 

\stepcounter{theorem}

\textit{Base case: the $G/G$--level:} The object $(G/G,\beta)$ has no nontrivial outgoing morphisms in the orbit category. Recall that $A_{\C P(V)}(G/G,\beta) \cong \Q[x_\beta]/(x_\beta^{m_\beta})$. We choose any $r_\beta \in C^{2m_\beta -1}(G/G,\beta)$ such that $dr_\beta = t_\beta^{m_\beta}$, and we define $\Phi_{(G/G,\beta)}(y_\beta)= r_\beta$. 

\textit{Second step: maximal proper subgroups:} Let $K < G$ be maximal (up to conjugacy).  Every morphism with source $(G/K,\alpha)$ factors through $(G/G,\beta)$ for some $\beta$. Since $\Phi_{(G/G,\beta)}$ is already defined, the compatibility requirement for $\Phi_{(G/K,\alpha)}$ is expressed in the commutative diagram
\begin{myeq}\label{commdiagmax}
\begin{tikzcd}
M(G/K,\alpha) \arrow[rr,"M_{(G/K,\alpha)}"] \arrow[d, "\Phi_{(G/K,\alpha)}"'] & &
\prod\limits_{\tiny (G/K,\alpha) \to (G/G,\beta)} M(G/G,\beta) \arrow[d, "\sqcap \Phi_{(G/G,\beta)}"] \\
C(G/K,\alpha) \arrow[rr,"C_{(G/K,\alpha)}"] & & \prod\limits_{(G/K,\alpha) \to (G/G,\beta)} C(G/G,\beta).
\end{tikzcd}
\end{myeq}
The bottom horizontal map $C(G/K,\alpha) \xrightarrow{C_{(G/K,\alpha)}} \prod C(G/G,\beta)$ is surjective by Proposition \ref{prop:limit-surjectivity-disconnected}. We have  
\[\big(\sqcap \Phi_{(G/G,\beta)}\big)( M_{(G/K,\alpha)}) (y_\alpha)= (\dots, r_\beta t_\beta^{m_\alpha - m_\beta}, \dots ).\]
Choose $z \in C^{2m_\alpha -1}(G/K,\alpha)$ such that $dz=t^{m_\alpha}$. It follows that 
\[d(C_{(G/K,\alpha)}(z) - \big(\sqcap \Phi_{(G/G,\beta)}\big)( M_{(G/K,\alpha)}) (y_\alpha))=0.\]
As the odd degree cohomology of $\prod C(G/G,\beta)$ is $0$, this class must be a coboundary $=d\hat{\nu}$. As $C_{(G/K,\alpha)}$ is surjective, there is a $\nu \in C^{2m_\alpha -2}(G/K,\alpha)$ with $C_{(G/K,\alpha)}(\nu)=\hat{\nu}$. Now define 
\[\Phi_{(G/K,\alpha)(y_\alpha)}= r_\alpha :=  z-d\nu.\]
It is straightforward to verify that with this definition the diagram \eqref{commdiagmax} commutes. 

\emph{Inductive construction of $\Phi_{(G/H,\alpha)}$:} Fix an object $(G/H,\alpha)$ and suppose that for all $(G/K,\beta)$ with $K \supsetneq H$ the maps $\Phi_{(G/K,\beta)} : M(G/K,\beta)\longrightarrow C(G/K,\beta) $ have already been constructed. We package all compatibility conditions using the inverse limit $\mathrm{Lim}_\alpha = \varprojlim_{K\supsetneq H} C(G/K,\beta). $ The structure maps in $C$ induce a canonical comparison map
\[\kappa_\alpha : C(G/H,\alpha) \longrightarrow \mathrm{Lim}_\alpha, \qquad \kappa_\alpha(z) = \big(\rho^C_{H,K}(z)\big)_{K}.\]
Using the already-defined maps $\Phi_{(G/K,\beta)}$, we obtain
\[L : M(G/H,\alpha) \longrightarrow \mathrm{Lim}_\alpha, \qquad L(z) = \big(\Phi_{(G/K,\beta)}(\rho^M_{H,K}(z)) \big)_{K}.\]
Then higher-level compatibility is equivalent to the single condition that the following diagram commutes
\stepcounter{theorem}
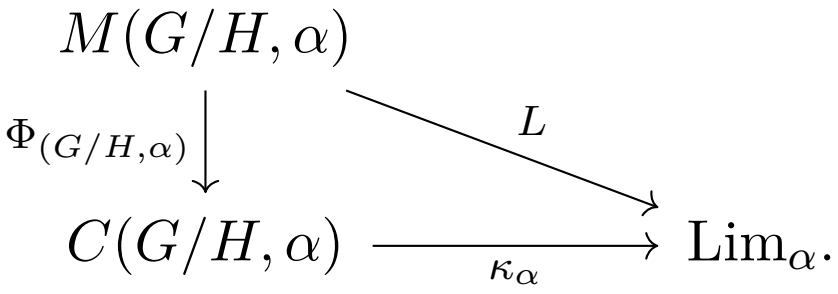
\begin{figure}[h]
\[
\begin{tikzcd}[column sep=huge]
M(G/H,\alpha)
\arrow[d,"\Phi_{(G/H,\alpha)}"']
\arrow[dr,"L"]
&
\\
C(G/H,\alpha)
\arrow[r,"\kappa_\alpha"']
&
\mathrm{Lim}_\alpha.
\end{tikzcd}
\]
\caption{The comparison diagram defining the map \(L\).}
\label{fig:comparison-diagram}
\end{figure}

We follow \Cref{fig:comparison-diagram} in the rest of the proof, adapting the argument in the maximal subgroup case in this context. Choose $z \in C^{2m_\alpha -1} (G/H,\alpha)$ such that $dz = t_\alpha^{m_\alpha}$. Then, one has $d(\kappa_\alpha(z) - L(y_\alpha))=0$. Now Corollary \ref{cor:limit-injective} implies that 
\[ H^{2m_\alpha -1}(\mathrm{Lim}_\alpha) \cong \varprojlim_{(G/H,\alpha) \to (G/K,\beta)} H^{2m_\alpha -1}(C(G/K,\beta))=0.\]
Then there exists $\hat{\nu} \in C^{2m_\alpha -2}(\mathrm{Lim}_\alpha)$ such that $d\hat{\nu}= \kappa_\alpha(z) - L(y_\alpha)$. Again as in the previous step , we obtain $\nu\in C^{2m_\alpha-2}(G/K,\alpha)$ such that $\kappa_\alpha(\nu)=\hat{\nu}$, and we define 
\[\Phi_{(G/H,\alpha)}(y_\alpha) = z-d\nu,\]
completing the inductive step. 
\qed

\section{Complete Flag manifolds} \label{compflag}
 Let $G$ be a finite group and let $V$ be a finite-dimensional complex $G$-representation. The complete flag manifold on $V$ is defined as the space 
\[\Fl(V)=\{0=W_0\subset W_1\subset\cdots\subset W_N=V\;\mid\;\dim_{\C}W_i=i\},\]
where $N=\dim_{\C}V.$
The group $G$ acts on $\Fl(V)$ through its linear action on $V$. 

\begin{mysubsection}{Fixed-point sets of complete flag manifolds} 
 We describe the fixed-point set $\operatorname{Fl}(V)^H$ for an arbitrary subgroup $H\leq G$. 
\begin{prop}\label{prop:disconnflag}
Let $V$ be a finite-dimensional complex $G$-representation. Suppose that 
\[V|_H = \bigoplus_{\chi\in\Lambda_H}(\chi\otimes\mathbb C^{n_\chi^H}),\]
where $\Lambda_H$ is the set of irreducible complex representations of $H$ appearing non-trivially in $V|_H$. Then, 
\begin{myeq}\label{eqn:flag1}
\Fl(V)^H \cong \begin{cases} \underset{\alpha\in \cA_H}{\coprod} \underset{\chi\in\Lambda_H}{\prod}
\Fl(\C^{n_\chi^H})  &\mbox{if } \dim(\chi)=1, \mbox{ for all } \chi \in \Lambda_H\\
 \varnothing &\mbox{otherwise, } \end{cases}
\end{myeq}
where $\cA_H$ is the set of orderings $(\chi_1,\dots,\chi_N)$ of elements of $\Lambda_H$, where each $\chi$ occurs $n_\chi^H$ times. 
\end{prop}

\begin{proof}
We note that a point of $\operatorname{Fl}(V)$ is fixed by $H$ if and only if the corresponding flag $ 0=W_0\subset W_1\subset\cdots\subset W_N=V $ consists entirely of $H$-invariant subspaces. In particular, if $\operatorname{Fl}(V)^H\neq\varnothing$, then for every $i$ the quotient $
W_i/W_{i-1}$ is a one-dimensional complex representation of $H$, and $V\cong\bigoplus_{i=1}^N W_i/W_{i-1}$. It follows that every irreducible representation in $\Lambda_H$ is one-dimensional.

Now write
$$V=\bigoplus_{\chi\in\Lambda_H}V_\chi,\qquad V_\chi \cong \chi\otimes\mathbb C^{n_\chi^H},$$
where $\sum_{\chi\in\Lambda_H}n_\chi^H=N$.  An $H$-invariant subspace of $V_\chi$ is then of the form $\chi\otimes A$ for a subspace $A\subseteq\mathbb C^{n_\chi^H}$. Let $0=W_0\subset W_1\subset\cdots\subset W_N=V$ be an $H$-fixed complete flag. Since every $W_i$ is $H$-invariant, we have
$$W_i = \bigoplus_{\chi\in\Lambda_H}W_{i,\chi}, \qquad W_{i,\chi}:=W_i\cap V_\chi. $$
Since $\dim_{\mathbb C}W_i-\dim_{\mathbb C}W_{i-1}=1, $ for every $i$ there is a unique character $\chi_i\in\Lambda_H$ suchthat $ \dim_{\mathbb C}W_{i,\chi_i}= \dim_{\mathbb C}W_{i-1,\chi_i}+1,$ while
$$ \dim_{\mathbb C}W_{i,\chi} = \dim_{\mathbb C}W_{i-1,\chi} \qquad \text{for }\chi\neq\chi_i. $$
Thus an $H$-fixed complete flag determines an ordering $ \alpha=(\chi_1,\ldots,\chi_N) $ of the characters in which each $\chi\in\Lambda_H$ occurs exactly
$n_\chi^H$ times, and hence an element of $\cA_H$. For such an $\alpha$, it follows that $\Fl(V)^H_\alpha = \prod_{\chi\in\Lambda_H} \Fl(\C^{n_\chi^H}).$
\end{proof} 

\vspace{0.2cm}

Thus, in the orbit category $\OO_G\wr F_{\operatorname{Fl}(V)},$ there are no objects of the form $(G/H,\alpha)$ lying over $G/H$ if $V|_H$ is not a sum of one-dimensional representations.
\end{mysubsection}

\vspace{0.2cm}

 \begin{mysubsection}{The cohomology algebra diagram of $\operatorname{Fl}(V)$} 
We denote the \emph{cohomology algebra diagram} of $\operatorname{Fl}(V)$ by $ A_{\operatorname{Fl}(V)} : \mathcal O_G\wr F_{\operatorname{Fl}(V)}
\longrightarrow \mathbf{GrAlg}_{\mathbb Q}.$ We describe this functor on objects and morphisms.

Suppose that $\operatorname{Fl}(V)^H\neq\varnothing$.  Then using Proposition \ref{prop:disconnflag} we get,
$$
\operatorname{Fl}(V)^H
=
\bigsqcup_{\alpha\in\mathcal A_H}
\operatorname{Fl}(V)^H_\alpha
\cong
\bigsqcup_{\alpha\in\mathcal A_H}
\prod_{\chi\in\Lambda_H}
\operatorname{Fl}(\mathbb C^{n_\chi^H}).
$$
We therefore have
$$
A_{\operatorname{Fl}(V)}(G/H,\alpha)
\cong
\bigotimes_{\chi\in\Lambda_H}
\frac{
\mathbb Q[x_{\chi,1},\ldots,x_{\chi,n_\chi^H}]
}{
\left(
e_1(x_{\chi,1},\ldots,x_{\chi,n_\chi^H}),
\ldots,
e_{n_\chi^H}(x_{\chi,1},\ldots,x_{\chi,n_\chi^H})
\right)
},
$$
where $e_i$ denotes the elementary symmetric functions.  Thus every object of $\mathcal O_G\wr F_{\operatorname{Fl}(V)}$ is assigned a graded commutative algebra generated by degree-two classes.

The morphisms $(G/H, \alpha) \to (G/K,\beta)$ in $\OO_G \wr F_{\Fl (V)}$ are of the form $(f,\psi)$ where $f$ is a composite of an inclusion and 
a conjugation. An inclusion $H \subset K$ with both $\Fl (V)^H\neq \varnothing$ and $\Fl (V)^K \neq \varnothing$, implies that the restriction map induces $i_H^K : \Lambda_K \to \Lambda_H$ with $n_\chi^H= \sum_{\tau \in {i^K_H}^{-1}(\chi)} n_\tau^K$, and the $\beta\in \cA_K$ is a refinement of the ordering $\alpha$.  This gives the following map on each factor of the cohomology algebra
\[\frac{\QQ[x_{\chi,1},\ldots,x_{\chi,n_\chi^H}]}{(e_1,\dots,e_{n_\chi^H})}\to \bigotimes_{\tau\in {i_H^K}^{-1}(\chi)} \frac{\QQ [x_{\tau,1},\dots, x_{\tau,n_\tau^K}]}{(e_1,\dots, e_{n_\tau^K})},\] 
with $x_{\chi,i}\mapsto x_{\tau_\beta,\beta_\tau(i)}$ where the ordering determined by $\beta$ identifies the $i^{th}$ copy of $\chi$ as the restriction of the $\beta_\tau(i)^{th}$ copy of $\tau_\beta$.  The conjugations give evident isomorphisms on cohomology algebras, and a self-map of $(G/H,\alpha)$ acts by the identity map. 
\end{mysubsection}

\vspace{0.2cm}

\begin{mysubsection}{A CDGA model for $\operatorname{Fl}(V)$} 
Next, we construct the diagram $M_{\Fl(V)}: \OO_G\wr F_{\Fl (V)} \to \mathbf{CDGA}$,  together with a natural quasi-isomorphism $\rho : M_{\Fl(V)} \to A_{\Fl(V)}$. With notations as in Proposition \ref{prop:disconnflag}, we define (for $\alpha\in \cA_H$)
\begin{myeq}\label{defnmfl}
 M_{\Fl(V)}(G/H,\alpha) =\bigotimes_{\chi\in \Lambda_H} \Big( \Lambda (\{x_{\chi,i}\}, \{y_{\chi,j}\}, 1\leq i,j \leq n_\chi^H ), d \Big),
\end{myeq}
 where $ |x_{\chi,i}|=2$, $|y_{\chi,r}|=2r-1
$, and $ d x_{\chi,i}=0$, for $ d y_{\chi,r}=E^H_{\chi,r}=e_r(x_{\chi,1},\ldots,x_{\chi,n_\chi^H})$. The map $\rho$ sends each $x_{\chi,i}$ to $x_{\chi,i}$ and $y_{\chi,j}$ to $0$. 
We now write down the effect of morphisms $(f,\psi) : (G/H,\alpha) \to (G/K,\beta)$ on $M_{\Fl(V)}$. The conjugations by elements of $ G$ induce evident isomorphisms, and the action of the self-maps of $(G/H,\alpha)$ is by the identity. Now suppose $f$ is induced by an inclusion $H\subset K$. Define $M_{\Fl(V)}(f,\psi) (x_{\chi,i})=x_{\tau_\beta,\beta_\tau(i)}$, so that it follows that $M_{\Fl(V)}(f,\psi)$ commutes with $\rho$. The definition on the generators implies
\[ M_{\Fl(V)}(f,\psi)(E^H_{\chi,r}) = \sum_{\substack{ r_1+\cdots+r_s=r\\ r_a\geq 0}} \sum_{\tau_j\in {i_H^K}^{-1}(\chi)} E_{\tau_1,r_1}^K \dots E_{\tau_s,r_s}^K.\]
We define
\[M_{\Fl (V)}(f,\psi) (y_{\chi,r}^H) = \frac{1}{r} \sum_{\substack{ r_1+\dots+r_s=r\\ r_a\geq 0}} \sum_{\tau_j\in {i_H^K}^{-1}(\chi)} \sum_{1\leq m \leq s}
r_m y_{\tau_m,r_m}^K \prod_{\substack{ 1\leq b\leq s\\ b\neq m}} E_{\tau_b,r_b}^K. \]
One directly verifies that $M_{\Fl (V)}(f,\psi)$ commutes with $d$, and defines a functor $\OO_G \wr F_{\Fl(V)}\to \mathbf{CDGA}$. 
\end{mysubsection}

\vspace{0.2cm}

\begin{mysubsection}
{Equivariant intrinsic formality of $\Fl(V)$} 
We now have the necessary constructions in order to prove the main theorem of this section. 
\begin{theorem} \label{flagintrformal}
The cohomology algebra $A_{\Fl(V)}$ is intrinsically formal. 
\end{theorem}

The proof of Theorem \ref{flagintrformal} proceeds analogously as Theorem \ref{eq-intr-form-CP}. The following proposition is the analog of Proposition \ref{prop:intrinCP}. 
 
\begin{prop}\label{prop:intrinFlag}  Let $C \in \mathbf{CDGA}^{\OO_G \wr F_{\Fl(V)}}$ be an injective diagram of CDGAs such that $\underline{H}^\ast(C) \cong A_{\Fl (V)}$ as functors from $\OO_G\wr F_{\Fl(V)}$ to graded commutative algebras. Then there exists a natural transformation $ \Phi : M_{\Fl(V)}
\to C $ which induces the above isomorphism on cohomology. 
\end{prop}
 
\begin{proof}
As the underlying space of $\Fl(V)$ is connected, there is only one object in $\OO_G\wr F_{\Fl(V)}$ that lies over $G/e$, and we write that as $(G/e.\ast)$. From \eqref{defnmfl}, we have
\[M_{\Fl(V)}(G/e,\ast) \cong \Big( \Lambda(x_1,\dots,x_N, y_1,\dots,y_N), d\Big),\quad d(x_i)=0, ~ d(y_i)=e_i.\]
 Choose cocycles $t_i \in C^2(G/e,\ast)^G$  (after averaging over $G$ if necessary) so that they represent the classes $x_i$ in $H^2$. We define $\Phi(G/e)(x_i)=t_i$ which then defines $\Phi(G/H,\alpha)(x_{\chi,i})$ at all objects $(G/H,\alpha)$ by naturality. We denote $\Phi(G/H,\alpha)(x_{\chi,i})$ by $t^H_{\chi,i}\in C^2(G/H,\alpha)$. It remains to coherently define $\Phi(G/H,\alpha)(y_{\chi,j})$, which is done in a similar manner as Proposition \ref{prop:intrinCP}. 

We note that the maps $(G/H,\alpha) \to (G/K,\beta)$ induce surjections on the cohomology diagram $A_{\Fl(V)}$, so that for the injective $\mbox{CDGA}$ $C$, Corollary  \ref{cor:limit-injective} applies. The inductive process to define $\Phi$ on the classes $y_{\chi,j}$ starts at the objects of the form $(G/G,\alpha)$. These possess an unique map $\rho_\alpha : (G/e,\ast) \to (G/G,\alpha)$, and then we define
\[\Phi(G/G,\alpha)(y_{\chi,j})= b_{\chi,j}\in C^{2j-1}(G/G,\alpha),  \]
where $b_{\chi,j}$ are chosen to satisfy $db_{\chi,j}=e_j(t^G_{\chi,1},\dots, t^G_{\chi,n_\chi^G})$ for $1\leq j \leq n_\chi^G$. In the inductive step, we define $\Phi(G/H,\alpha)(y_{\chi,j})$ assuming that $\Phi(G/K,\beta)$ has been defined for all bigger subgroups $K$. Let
\[\Lim_\alpha = \underset{(G/H,\alpha)\to (G/K,\beta)}{\varprojlim} C(G/K,\beta),\]
where the limit is taken over the full subdiagram consisting of objects receiving a morphism from $(G/H,\alpha)$. The structure maps of $C$ induce 
$\kappa_\alpha \colon C(G/H,\alpha) \to \Lim_\alpha$, and the induction hypothesis induces a map $L_\alpha : M_{\Fl(V)}\to \Lim_\alpha$. The inductive step will be completed once we lift $L_\alpha$ to $C(G/H,\alpha)$ along $\kappa_\alpha$ (defining $\Phi(G/H,\alpha)$) which agrees with the chosen map on the generators $x_{\chi,i}$. 

Fix $\chi\in\Lambda_H$ and $1\leq r\leq n_\chi^H$. Since $L_\alpha$ is a CDGA morphism, we have
%\begin{myeq}\label{eqn:17}
%\begin{aligned}
\[\kappa_\alpha(e_r(t_{\chi,1}^H,\dots, t_{\chi,n_\chi^H}^H))   = e_r \big( L_\alpha(x_{\chi,1}), \dots, L_\alpha(x_{\chi,n_\chi^H}) \big)  = L_\alpha(E_{\chi,r}^H)  = L_\alpha(dy_{\chi,r})   = dL_\alpha(y_{\chi,r}).\]
%\end{aligned}
%\end{myeq}
Choose $\tilde{ b}_{\chi,r} \in C^{2r-1}(G/H,\alpha) $ such that $d \tilde{ b}_{\chi,r} =e_r(t_{\chi,1}^H,\dots, t_{\chi,n_\chi^H}^H) $. Then, we have $d(\kappa_\alpha(\tilde{b}_{\chi,r}) - L_\alpha(y_{\chi,r}))=0$. By Corollary  \ref{cor:limit-injective}, the cohomology of $\Lim_\alpha$ is concentrated in even degrees, so that $ \kappa_\alpha(\tilde{b}_{\chi,r}) - L_\alpha(y_{\chi,r})$ must equal $d(c)$. Choose $\hat{c} \in C^{2r-2}(G/h,\alpha)$ such that $\kappa_\alpha(\hat{c})=c$. Define $b_{\chi,r}= \tilde{b}_{\chi,r}-d(\hat{c})$, and $\Phi(G/H,\alpha)(y_{\chi,r})=b_{\chi,r}$. We assume that $b_{\chi,r}$ is fixed by the self-maps of $(G/H,\alpha)$, by averaging over this group if necessary. Observe that 
\[\kappa_\alpha(b_{\chi,r})=\kappa_\alpha(\tilde{b}_{\chi,r})-d(c)=L_\alpha(y_{\chi,r}),\] 
and 
\[db_{\chi,r}=d \tilde{ b}_{\chi,r} =e_r(t_{\chi,1}^H,\dots, t_{\chi,n_\chi^H}^H).\]
This completes the inductive step.
\end{proof}   
\end{mysubsection}

\vspace{0.2cm}

\section{Equivariant Intrinsic formality of regular quotients}\label{eqintrformgen}

We show that graded  algebras which are level-wise even regular quotients are intrinsically formal in $\DGA^{\EE}$ where $\EE$  is a finite discrete groupoid over $\Opn$. Apart from complex projective spaces and complete flag manifolds, whose cohomology algebras are intrinsically formal for general finite groups, this implies that the cohomology algebras of partial flag manifolds and in particular Grassmannians over the group $C_{p^n}$, are intrinsically formal.

\begin{mysubsection}{A filtration on $\EE$} Let $\phi : \EE \to \Opn$ be the map which makes $\EE$ a discrete groupoid over $\Opn$. Note that this implies that the morphisms in $\EE$ are generated by $c\to d$ where $\phi(c)=C_{p^n}/C_{p^k}$ and $\phi(d)= C_{p^n}/C_{p^{k+1}}$. As defined in \S \ref{diagconncomp}, the category of connected components $\Opn\wr F_X$ for a compact $C_{p^n}$-space $X$, gives an example of such a category. 

For $0\leq k \leq n$, write $\Opn^{(k)}$ to be the full subcategory on the objects 
\[C_{p^n}/C_{p^{n-k}},  C_{p^n}/C_{p^{n-k+1}}, \dots, C_{p^n}/C_{p^n}.\]
 Let $\EE^{(k)} = \phi^{-1} \Opn^{(k)}$. This gives a filtration on $\EE$ 
\begin{myeq}\label{filtE}
\phi^{-1}(C_{p^n}/C_{p^n}) = \EE^{(0)}\subset \EE^{(1)} \subset \dots \subset \EE^{(n)}= \EE,
\end{myeq}
and $\EE^{(k)}\setminus \EE^{(k-1)}$ is the groupoid $\phi^{-1}(C_{p^n}/C_{p^{n-k}})$. 

\end{mysubsection}

\begin{definition}
Let $\phi : \EE \to \Opn$ be as above. We define a poset $\cP(\EE)$ with the objects
\[\operatorname{Ob}(\cP(\EE))=\operatorname{Ob}(\EE)/\sim, \quad \mbox{where } x \sim y \mbox{ if there exists }  x\to y \in \EE \mbox{ and } \phi(x)=\phi(y),\]
and 
\[[a]\leq [b] \mbox{ if there exists } a \to b \in \EE. \]  
\end{definition}

\vspace{0.2cm}

Note that $\cP(\Opn)$ is the linear poset 
\[C_{p^n}/e \leq C_{p^n}/C_{p}\leq \dots \leq C_{p^n}/C_{p^n}.\]
Also observe that $x \mapsto [x]$ gives a functor $\EE \to \cP(\EE)$. 

\begin{mysubsection}{Algebras with trivial Weyl group action}
We write down a $\DGA$-model for an algebra which is a composite  $\EE \to \cP(\EE) \to  \mathbf{GrAlg}$ under the condition that, levelwise, it is a polynomial algebra modulo a regular ideal. 
\begin{definition}
We say that an object $A$ of $\DGA^\EE$ has trivial Weyl group action if it is a composite $\EE\to \cP(\EE) \xrightarrow{\cA} \DGA$. This is equivalent to \\
1) The action of $\operatorname{Mor}_\EE(c,c)$ on $A(c)$ is trivial. \\
2) For $\sigma: c_1\to c_2 \in \EE$ with $\phi(c_1)=\phi(c_2)$, $A(c_1)=A(c_2)=\cA([c_1])$ and $A(\sigma) : A(c_1) \to A(c_2)$ is the identity. 
\end{definition}

\vspace{0.2cm}

We note that a trivial Weyl group action on the cohomology implies that the $\DGA$ has a model with trivial action. 
\begin{prop}\label{comptriv}
Let $C \in \DGA^\EE$ be such that $H^\ast(C)$ has trivial Weyl group action. Then, there exists a quasi-isomorphism $\hat{C}\to C\in \DGA^\EE$ such that $\hat{C}$ has trivial Weyl group action.
\end{prop}

\begin{proof}
For $c \in \Ob(\EE)$, $\Mor_\EE(c,c)$ is a subgroup of $\Mor_{\Opn}(\phi(c),\phi(c))$ by the discrete groupoid condition. Define $\hat{C}(c)=C(c)^{\Mor_\EE(c,c)}$ which has trivial Weyl group action. Note that the averaging map  
\[C(c) \xrightarrow{\xi} \hat{C}(c), \quad  \xi(x)=\frac{1}{\#\Mor_\EE(c,c)} \sum_{g\in \Mor_\EE(c,c)} g(x),\]
satisfies $\hat{C}(c) \to C(c) \xrightarrow{\xi} \hat{C}(c)$ equals the identity. Therefore, the inclusion $\hat{C}(c) \to C(c)$ is injective on cohomology. The image is the fixed points $H^\ast(C(c))^{\Mor_\EE(c,c)}$. This completes the proof. 
\end{proof}

\vspace{0.2cm}

Assume that $A\in \mathbf{GrAlg}^\EE$ has trivial Weyl group action, and that for every $c\in \EE$, 
\begin{myeq}\label{regcond}
A(c) \cong \frac{\Q[x_1^c,\dots, x_{r(c)}^c]}{(f_1^c, \dots, f_{s(c)}^c)}, \mbox{ where } \deg(x_j) \mbox{ is even, and } f_i \mbox{ form a regular sequence}. 
\end{myeq}  
We now form a free $\DGA$ model $\sM_A$ of $A$ with 
\begin{myeq}\label{defsm}
\sM_A(c) = (\Lambda_\Q(x_1^c,\dots, x_{r(c)}^c, y_1^c,\dots, y_{s(c)}^c), d) \mbox{ with } \deg(y_j)=\deg(f_j)-1, \quad d(x_j)=0, \quad d(y_j)=f_j.
\end{myeq}
We construct $\sM_A$ so that it has trivial Weyl group action, that is, as $\EE\to \cP(\EE) \xrightarrow{M_A} \DGA$. Note that we have a commutative diagram of categories and functors 
\[ \xymatrix{ \EE \ar[rr]^-{\phi} \ar[d] && \Opn \ar[d]\\
\cP(\EE) \ar[rr]^-{\cP(\phi)} && \cP(\Opn). }\] 
This commutative diagram respects the filtrations on $\EE$ and $\Opn$ in the sense that the following diagram commutes.
\[ \xymatrix{ \EE^{(k)} \ar[rr]^-{\phi} \ar[d] && \Opn^{(k)} \ar[d]\\
\cP(\EE)^{(k)} \ar[rr]^-{\cP(\phi)} && \cP(\Opn)^{(k)} }\] 
The functor $M_A$ is defined on objects using \eqref{defsm}. It suffices to define $M_A([c_1]\to [c_2])$ where $\phi(c_1)= C_{p^n}/C_{p^{n-k}}$ and $\phi(c_2)= C_{p^n}/C_{p^{n-k+1}}$. Note that there is a quasi-isomorphism $M_A([c])\to A(c)$, and we are looking for a lift
\[\xymatrix{ & &  M_A([c_2]) \ar[d]^{\simeq} \\
M_A([c_1]) \ar@{-->}[rru]\ar[r]_-{\simeq} & A(c_1) \ar[r] & A(c_2)}.\]
Using the lifting lemma \cite[Lemma 12.4]{FHT}, the dotted arrow exists as $M_A([c_2])\to A(c_2)$ is a surjective quasi-isomorphism. This defines $M_A \in \DGA^{\cP(\EE)}$ and $\sM_A\in \DGA^\EE$ as the composite $\sM_A : \EE \to \cP(\EE) \xrightarrow{M_A} \DGA$.  
\end{mysubsection}

\vspace{0.2cm}

\begin{theorem} \label{regquotcpn}
Let $\EE$ be a finite, discrete groupoid over $\Opn$, and let $A\in \mathbf{GrAlg}^\EE$ have trivial Weyl group action. Suppose that $A$ satisfies \eqref{regcond}. Then, $A$ is intrinsically formal.
\end{theorem}

\begin{proof}
We show that for any injective CDGA diagram $C: \EE\to \DGA$ such that $H^*(C)\cong A$, there exists a natural quasi-isomorphism
\[\eta\colon \sM_A\Longrightarrow C.\]
By Proposition \ref{comptriv}, we may assume that $C$ has trivial Weyl group action. Let
\[\EE^{(0)}\subseteq \EE^{(1)} \subseteq \dots \subseteq \EE^{(n)}=\EE\]
be the filtration \eqref{filtE}. We construct $\eta$ inductively along this filtration. As both $\EE$ and $C$ have trivial Weyl group action, we may construct $\hat{\eta} : M_A \Longrightarrow C$. Suppose that we have constructed a natural transformation
\[ \hat{\eta}_j :  M_A|_{\cP(\EE)^{(j)}} \Longrightarrow C|_{\cP(\EE)^{(j)}}\]
whose components are quasi-isomorphisms. We know that $\cP(\EE)^{(j+1)} \setminus \cP(\EE)^{(j)}$ is a discrete groupoid which is mapped by $\cP(\phi)$ to the orbit $C_{p^n}/C_{p^{n-j-1}}$. Fix $a\in \cP(\EE)^{(j+1)}\setminus \cP(\EE)^{(j)}$.  Let $\{a_1,\dots, a_t\}$ be the distinct objects in $\cP(\EE)^{(j)} \setminus \cP(\EE)^{(j-1)}$ which support a morphism $a\to a_i$. For each $i$, let $\MM_{a_i}$ denote the full subcategory of $a\downarrow \cP(\EE)^{(j)}$ whose objects $a \to d$ support a factorization $a\to a_i \to d$. By the divisibility condition in Definition \ref{defgpdover}, the matching category admits a decomposition
\[a\downarrow\cP(\EE)^{(j)} = \coprod_{i=1}^{t}\MM_{a_i}.\]
This gives the formula 
\[ \varprojlim_{a \downarrow \cP(\EE)^{(j)}} C|_{\EE^{(j)}} \cong \prod_{i=1}^t ~ \varprojlim_{a\downarrow \MM_{a_i}} C|_{\MM_{a_i}}.\]
Now $\xi_i : a\to a_i$ is the initial object of each $\MM_{a_i}$. Consequently,
\[\varprojlim_{a\downarrow \cP(\EE)^{(j)}} C|_{\cP(\EE)^{(j)}} \cong \prod_{i=1}^{t} C(a_i).\]
By Proposition \ref{prop:limit-surjectivity}, the canonical map
\[\Phi_C\colon C(a)\longrightarrow \prod_{i=1}^{t}C(a_i), \qquad \Phi_C=\prod_{i=1}^{t}C(\xi_i), \]
is surjective. Similarly, put
\[\Phi_M=\prod_{i=1}^{t} M_A(\xi_i), \mbox{ and } \eta_D=\prod_{i=1}^{t}\hat{\eta}_j(a_i).\]
In order to complete the proof by induction, we need to define $\hat{\eta}_{j+1}(a)$ so that the following diagram commutes.  
\begin{myeq}\label{eqncommreg}
\begin{tikzcd}
M_A(a) \ar[r,"\hat{\eta}_{j+1}(a)"] \ar[d,"\Phi_M"]      & C(a) \ar[d,"\Phi_C"] \\
\displaystyle \prod_{i=1}^{t}M_A(a_{i}) \ar[r,"\eta_D"] & \displaystyle \prod_{i=1}^{t} C(a_{i})
\end{tikzcd}
\end{myeq}

Recall that
\[M_A(a)=(\Lambda(x_1,\dots,x_{r(a)}, y_1,\dots,y_{s(a)}),d),  \mbox{ where } dx_l=0,\qquad dy_l=f_l, \]
with $\deg(x_l)=$ even.

\medskip

\noindent
\textbf{Definition on the even generators.}
For each $l$, put
\[\kappa_l=\eta_D\Phi_M(x_l).\]
Choose a cocycle $\mu_l\in C(a)$ representing the cohomology class corresponding to $[x_l]$. Since the cohomology isomorphisms are compatible with the structure maps, we have
\[[\Phi_C(\mu_l)]=[\kappa_l].\]
Hence there exists
\[v_l\in\prod_{i=1}^{t}C(a_i), \mbox{ such that } dv_l=\kappa_l-\Phi_C(\mu_l).\]
By the surjectivity of $\Phi_C$, choose $\nu_l\in C(a)$ satisfying $\Phi_C(\nu_l)=v_l$. Define $z_l=\mu_l+d\nu_l$. Then
\[dz_l=0,\qquad \Phi_C(z_l)=\kappa_l,\]
and $[z_l]$ corresponds to $[x_l]$.

\medskip

\noindent
\textbf{Definition on the odd generators.}
Put
\[\kappa'_l=\eta_D\Phi_M(y_l).\]
Since $\eta_D$ is a $\DGA$ map, we have
\[d\kappa'_l=f_l(\kappa_1,\dots,\kappa_{r(a)})=\Phi_C\bigl(f_l(z_1,\dots,z_{r(a)})\bigr).\]
Thus $f_l(z_1,\dots,z_{r(a)})$ is a cocycle whose image under $\Phi_C$ is a coboundary. As the cohomology class $f_l(x_1,\dots,x_{r(a)})$ is $0$, there exists $t_l\in C(a)$ such that
\[dt_l=f_l(z_1,\dots,z_{r(a)}).\]
Now
\[\delta_l=\kappa'_l-\Phi_C(t_l)\]
is an odd-degree cocycle in $\prod_i C(a_i)$. Since
\[ H^{\mathrm{odd}}\left(\prod_{i=1}^{t}C(a_i)\right)=0,\]
there exists $h_l\in\prod_i C(a_i)$ such that $dh_l=\delta_l$. By the surjectivity of $\Phi_C$, choose $v_l\in C(a)$ with 
$\Phi_C(v_l)=h_l$. Set $w_l=t_l+dv_l$. Then
\[dw_l=f_l(z_1,\dots,z_{r(a)}), \qquad \Phi_C(w_l)=\kappa'_l.\]

\vspace{0.2cm}

Therefpre, the assignments
\[x_l\longmapsto z_l,\qquad y_l\longmapsto w_l,\]
define a $\DGA$ map
\[ \hat{\eta}_{j+1}(a) :  M_A(a) \longrightarrow C(a) \]
such that the diagram \eqref{eqncommreg} commutes. Moreover, the induced cohomology map is the prescribed isomorphism
\[H^*(M_A(a))\cong A(a)\cong H^*(C(a)).\]
Hence $\hat{\eta}_{j+1}(a)$ is a quasi-isomorphism.
\end{proof}

\vspace{0.2cm}

\begin{mysubsection}{Equivariant Grassmannians} 
Let $V$ be a complex representation of $G=C_{p^n}$, and let $\Gr_d(V)$ be the Grassmannian of $d$-planes in $V$. The $G$-action on $V$ induces a $G$-action on $\Gr_d(V)$. As $G$ is Abelian, $V = \underset{i=1}{\overset{k}{\bigoplus}} n_i \phi_i$, where $\phi_i$'s are one-dimensional. We may compute the diagram of connected components using \cite[Proposition 5.6]{basu2026rationalstablehomotopytype}. For subgroups $H\subset G$, write
\[i_H^* V= \bigoplus_{j=1}^{k_H} n^H_j \psi^H_j,\] 
with each $\psi_j^H$ one-dimensional. We then have 
\begin{prop}(\cite[Proposition 5.6]{basu2026rationalstablehomotopytype}) \label{hfixpts}
\[\Gr_d(V)^H \simeq \bigsqcup_{\substack{0\leq m_j \leq n_j^H, \\ \sum_j m_j  = d }} \mbox{ } \prod_{j=1}^{k_H} \Gr_{m_j}(\C^{n_j^H}).\]
\end{prop}

The cohomology of $\Gr_d(\C^m)$ is a polynomial algebra on suitable Chern classes modulo a regular ideal. More explicitly, 
\[H^*(\Gr_d(V);\Q) \cong \frac{\Q[c_1,\dots,c_d]}{(c'_{n-d+1},\dots, c'_{n})}.\]
where $|c_j|=2j$, and $c'_j$ with $|c'_j|=2j$ are described by the equation
\[(1+c_1+\dots+c_d)(1+c'_1+\dots ) =1.\]

The cohomology algebra diagram of $\Gr_d(V)$ for $G=C_{p^n}$  is the functor 
\[A_{\Gr_d(V)}: \Opn\wr F_{\Gr_d(V)} \longrightarrow \mathbf{GrAlg}_{\Q}\]
 described as follows. An object of $\Opn\wr F_{\Gr_d(V)}$ is given by $(G/H,\alpha)$ where $\alpha= (m_1,\dots, m_k)$ defined in the expression of Proposition \ref{hfixpts}. By the K\"unneth theorem, the algebra assigned to the object $(G/H,\alpha)$ is
\[A_{\Gr_d(V)}(G/H,\alpha)= \underset{j=1}{\overset{k_H}{\bigotimes}}\frac{\Q[c_{r,j}\mid  1\leq r\leq m_j]}{(c'_{n^H_j-m_j+1,j},\dots,c'_{n^H_j,j})}.\]
In particular, this satisfies \eqref{regcond}. Therefore, by Theorem \ref{regquotcpn} we deduce the following result.
\begin{theorem}\label{formgrass}
 Let $V$ be a complex representation of $C_{p^n}$. The diagram 
\[A_{\operatorname{Gr}_d(V)}: \Opn\wr F_{\operatorname{Gr}_d(V)} \longrightarrow \mathbf{GrAlg}_{\Q},\]
  is equivariantly intrinsically formal.
\end{theorem}
\end{mysubsection}

\vspace{0.2cm}

\begin{mysubsection}{Equivariant Flag manifolds}
Let $V$ be a complex representation of $G=C_{p^n}$, and let $\Fl_{d_1,\ldots,d_r}(V)$ denote the variety of flags
$$W_1\subset W_2\subset\cdots\subset W_r\subset V, \qquad \dim_{\C}W_\ell=d_\ell, $$
where $0<d_1<\cdots<d_r<\dim_{\C}V$. The $G$-action on $V$ induces a $G$-action on $\Fl_{d_1,\ldots,d_r}(V)$. As $G$ is abelian, we may write $ V=\bigoplus_{i=1}^{k}n_i\phi_i, $ where the $\phi_i$'s are pairwise non-isomorphic one-dimensional representations of $G$. For a subgroup $H\subset G$, write $i_H^*V=\bigoplus_{j=1}^{k_H}n_j^H\psi_j^H,$ where the $\psi_j^H$'s are pairwise non-isomorphic one-dimensional representations of $H$.

For each subgroup $H\subset G$, the fixed-point space $\Fl_{d_1,\ldots,d_r}(V)^H$ admits the following decomposition.
\begin{prop}
For every subgroup $H\subset G$, there is an isomorphism
$$\Fl_{d_1,\ldots,d_r}(V)^H \cong \bigsqcup_{\substack{0\leq m_{1,j}\leq\cdots\leq m_{r,j}\leq n_j^H\\ \sum_{j=1}^{k_H}m_{\ell,j}=d_\ell}} \prod_{j=1}^{k_H} \Fl_{m_{1,j},\ldots,m_{r,j}}(\C^{n_j^H}).$$
\end{prop}

\begin{proof}
An $H$-fixed flag consists of $H$-invariant subspaces $ W_1\subset W_2\subset\cdots\subset W_r\subset V.$ Since $H$ is Abelian, its complex representations are completely reducible. Consequently, each $W_\ell$ decomposes into its intersections with the $H$-isotypical components of $V$: $W_\ell=\bigoplus_{j=1}^{k_H}(W_\ell\cap V_j^H),$ where $V_j^H\cong\C^{n_j^H}$ is the $\psi_j^H$-isotypical component. Put $m_{\ell,j}=\dim_{\C}(W_\ell\cap V_j^H).$ The inclusions of the flag give $m_{1,j}\leq\cdots\leq m_{r,j},$ and the dimension conditions give $\sum_{j=1}^{k_H}m_{\ell,j}=d_\ell.$ For a fixed collection of integers $m_{\ell,j}$, the choices of the subspaces $W_\ell\cap V_j^H$ form the partial flag variety $\Fl_{m_{1,j},\ldots,m_{r,j}}(\C^{n_j^H}).$ Conversely, any such collection of flags in the isotypical components determines an $H$-fixed flag in $V$. This establishes the asserted decomposition.
\end{proof}

We next describe the cohomology algebra of a partial flag variety. Let $N=\dim_{\C}V$, and put $ d_0=0,$ and $ d_{r+1}=N.$ For $1\leq i\leq r+1$, set $q_i=d_i-d_{i-1}.$ The cohomology algebra of $\Fl_{d_1,\ldots,d_r}(\C^N)$ is a polynomial algebra on suitable Chern classes modulo a regular sequence. More explicitly,
$$H^*(\Fl_{d_1,\ldots,d_r}(\C^N);\Q)\cong\frac{\Q[c_{i,s}\mid 1\leq i\leq r+1,\ 1\leq s\leq q_i]}{(R_1,\ldots,R_N) },$$
where $|c_{i,s}|=2s$, and $R_\ell$, with $|R_\ell|=2\ell$, is the coefficient of $t^\ell$ in
$$\prod_{i=1}^{r+1} \left(1+\sum_{s=1}^{q_i}c_{i,s}t^s\right)-1.$$
These relations arise from the Whitney sum formula applied to the successive quotient bundles of the tautological flag.

The cohomology algebra diagram of $\Fl_{d_1,\ldots,d_r}(V)$ for $G=C_{p^n}$ is the functor
$$A_{\Fl_{d_1,\ldots,d_r}(V)}:\Opn\wr F_{\Fl_{d_1,\ldots,d_r}(V)} \longrightarrow \mathbf{GrAlg}_{\Q},$$
described as follows. An object of $\Opn\wr F_{\operatorname{Fl}_{d_1,\ldots,d_r}(V)}$ is given by $(G/H,\alpha)$, where $\alpha=(m_{\ell,j})_{\substack{1\leq\ell\leq r\\1\leq j\leq k_H}}$ satisfies
$$0\leq m_{1,j}\leq\cdots\leq m_{r,j}\leq n_j^H, \qquad \sum_{j=1}^{k_H}m_{\ell,j}=d_\ell.$$
Set $m_{0,j}=0,$ $m_{r+1,j}=n_j^H,$ and $q_{i,j}=m_{i,j}-m_{i-1,j},$ $ 1\leq i\leq r+1. $ By the K\"unneth theorem, the algebra assigned to the object $(G/H,\alpha)$ is
$$A_{\operatorname{Fl}_{d_1,\ldots,d_r}(V)}(G/H,\alpha) \cong \bigotimes_{j=1}^{k_H} \frac{\Q[c_{i,s,j}\mid 1\leq i\leq r+1,\ 1\leq s\leq q_{i,j}] }{ (R_{1,j},\ldots,R_{n_j^H,j}) }, $$
where $|c_{i,s,j}|=2s$, and $R_{\ell,j}$ is the coefficient of $t^\ell$ in $\prod_{i=1}^{r+1} \left(1+\sum_{s=1}^{q_{i,j}}c_{i,s,j}t^s\right)-1.$ In particular, the algebra assigned to each object is a polynomial algebra modulo a regular sequence. Therefore, this satisfies \eqref{regcond}. Using Theorem \ref{regquotcpn}, we deduce the following result.

\begin{theorem}\label{formflag}
Let $V$ be a complex representation of $C_{p^n}$, and let $0<d_1<\cdots<d_r<\dim_{\C}V$. The diagram
\[A_{\operatorname{Fl}_{d_1,\ldots,d_r}(V)}: \Opn\wr F_{\operatorname{Fl}_{d_1,\ldots,d_r}(V)} \longrightarrow \mathbf{GrAlg}_{\Q},\]
is equivariantly intrinsically formal.
\end{theorem}
\end{mysubsection}

\vspace{0.2cm}

\section{A non-formal example} \label{nonform}
In contrast with \S \ref{eqintrformgen}, we observe that for a diagram $A$ of CDGAs, even if each value $A(G/H)$ is a regular quotient, it does not follow that $A$ is intrinsically formal. Our example lies over the orbit category $\OO_{C_p}$ of the group $C_p$ described in the picture
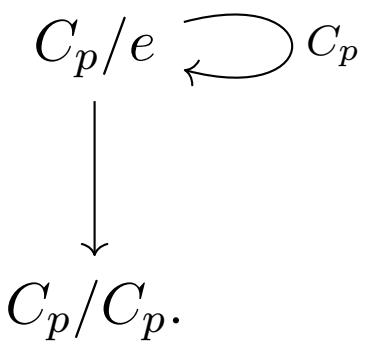
\[\begin{tikzcd}[row sep=large]
C_p/e \arrow[d]\arrow[loop right, "C_p"]\\
C_p/C_p.
\end{tikzcd}\]
Consider the diagram $A$ defined as
\[A(C_p/e)=\Lambda(x_4,y_4)/\langle x_4y_4\rangle, \qquad A(C_p/C_p)=\Lambda(u_4,v_7),\]
with zero differential, and structure map
\[x_4\longmapsto 0, \qquad y_4\longmapsto u_4.\]
Note that $A(C_p/e)$ and $A(C_p/C_p)$ are both regular quotients of free algebras.

\begin{prop}\label{prop:nonexamp}
 As an $\OO_{C_p}$-diagram of graded algebras, $A$ is not intrinsically formal. 
 \end{prop}
 \begin{proof}  
 We show this by considering the following two $\mathcal{O}_{C_p}$-diagrams of $\DGA$s which are not weakly equivalent, but their cohomology algebra diagrams are isomorphic to $A$.
\begin{mysubsection}{The diagram $B$}
\[ B(C_p/e)=\Lambda(x_4,y_4,z_7,w_7,sw_8), \qquad dz_7=x_4y_4,\quad dw_7=sw_8,\quad d(sw_8)=0, \]
\[B(C_p/C_p) = \Lambda(u_4,v_7), \qquad d=0,\]
with structure map
\[ x_4\mapsto 0, \qquad y_4\mapsto u_4, \qquad z_7\mapsto 0, \qquad w_7\mapsto v_7, \qquad sw_8\mapsto 0.\]
\end{mysubsection}

\vspace*{0.2cm}

\begin{mysubsection}{The diagram $C$}
\[ C(C_p/e) = \Lambda(x_4,y_4,z_7), \qquad dz_7=x_4y_4, \]
\[ C(C_p/C_p) = \Lambda(u_4,v_7), \qquad d=0,\]
with structure map
\[ x_4\mapsto 0, \qquad y_4\mapsto u_4, \qquad z_7\mapsto v_7. \]
\end{mysubsection}

\vspace*{0.2cm}

Note that as $\mathcal{O}_{C_p}$-diagram of graded algebras, $H^*(B)\cong H^*(C)\cong A$. In fact, there is a map of algebras $B\to I(A)$, where $I(A)$ is the injective envelope of  $A$ given by 
\[I(A)(C_p/e)=\wedge(x_4,y_4,w'_7,sw'_8)/\langle x_4y_4 \rangle, \qquad dx_4=dy_4=0, dw_7'=sw_8'\] 
\[I(A)(C_p/C_p)=\wedge(u_4,v_7),\qquad d=0,\]
inducing an isomorphism in cohomology. We prove that $B$ and $C$ are not weakly equivalent as $\mathcal O_{C_p}$-diagrams of $\DGA$s. For this purpose, we prove the following
\begin{enumerate}
    \item $B$ and $C$ are minimal in the sense of \cite[Definition 5.19]{LS02}.
    \item $B$ and $C$ are not isomorphic.
\end{enumerate}

The fact that $B$ and $C$ are not isomorphic follows from the construction, as $B(C_p/e)$ has more algebra generators than $C(C_p/e)$. We check that $B$ and $C$ are minimal in \Cref{prop: minimalproof}. Now the proof of the proposition follows from  \cite[Theorem 3.8]{LS02}, which proves that minimal weakly equivalent algebras are isomorphic.
\end{proof}

\vspace*{0.2cm}

In order to verify the minimality of $B$ and $C$, we recall how the minimal model of a $\mathcal{O}_G$-$\DGA$ was constructed inductively in \cite{LS02}. Let $U$ be a $\mathcal{O}_G$-$\DGA$ and let $ \rho_n:M_n\longrightarrow U$
denote the $n$-th stage of the construction. Given $\rho_n$, we form a fibrant replacement $ M_n'= M_n\otimes \mathbb Q(B\oplus \Sigma B)$ together with a factorization
$$\xymatrix{& M_n\ar[dl]_{\alpha} \ar[dr]^{\rho} & \\
M_n' \ar[rr]^{\beta} & & B }$$
where $\alpha$ is a quasi-isomorphism and $\beta$ is a surjection. Writing $R_n=\ker(\beta)\oplus \underline{\mathbb Q},$ the next stage is obtained by adjoining generators corresponding to $\underline{V}^{\,n+1}=\underline{H}^{\,n+2}(R_n).$ If $\underline{V}^{\,n+1}$ is not injective as an object of $\Vect^*_{C_p}$, we replace it by its injective envelope as prescribed in \cite{LS02}. The elementary extension then yields $M_{n+1}=M_n(\underline{V}^{n+1})$.
\begin{prop}\label{prop: minimalproof}
    The $\mathcal{O}_{C_p}$-diagram of $\DGA$s $B$ and $C$ of Proposition \ref{prop:nonexamp} are minimal.
\end{prop}
\begin{proof}

Since $B$ has no generators in degrees $\leq 3$, we begin with $ M_3=\underline{\mathbb Q}.$ The first nontrivial stage occurs in degree $4$, where one computes
$$\underline{V}^{\,4}(C_p/e)= \mathbb Q_{\Sigma x_5}\oplus \mathbb Q_{\Sigma y_5}, \qquad \underline{V}^{\,4}(C_p/C_p) = \mathbb Q_{\Sigma u_5}.$$
This object is injective in $\Vect^*_{C_p}$ by \cite[Proposition 4.1]{santhanam2023equivariant}. Hence
$$M_4= \begin{cases}
\Lambda(a_4,b_4), & \text{at } C_p/e,\\
\Lambda(e_4), & \text{at } C_p/C_p,\end{cases}$$
with structure maps
$$a_4\mapsto 0, \qquad b_4\mapsto e_4,$$
and zero differential. A direct computation shows that no new generators appear in degrees $5$ and $6$. Thus
$ M_6\cong M_4. $ The next nontrivial stage occurs in degree $7$. One finds
$$\underline{V}^{\,7}(C_p/e)=\mathbb Q_{a_4b_4-\Sigma z_8},\qquad \underline{V}^{\,7}(C_p/C_p) = \mathbb Q_{\Sigma v_8}.$$
The structure map in $\underline{V}^{\,7}$ is zero, hence $\underline{V}^{\,7}$ is not injective. Following the procedure of \cite{LS02}, we replace it by an injective resolution. This introduces generators $f_7$ and $sf_8$ satisfying $ d(f_7)=sf_8.$ The resulting stage is
$$M_7= \begin{cases}
\Lambda(a_4,b_4,c_7,f_7,sf_8), & \text{at } C_p/e,\\
\Lambda(e_4,g_7), & \text{at } C_p/C_p,\end{cases}$$
with structure maps
$$a_4\mapsto 0,\qquad b_4\mapsto e_4,\qquad c_7\mapsto 0,\qquad f_7\mapsto g_7,\qquad sf_8\mapsto 0,$$
and differential
$$d(a_4)=d(b_4)=d(e_4)=d(g_7)=0, \qquad d(c_7)=a_4b_4, \qquad d(f_7)=sf_8.$$
The comparison map $\rho_7:M_7\to B$ is given by
$$ a_4\mapsto x_4,\qquad b_4\mapsto y_4,\qquad c_7\mapsto z_7,\qquad f_7\mapsto w_7,\qquad sf_8\mapsto sw_8,$$
at the orbit $C_p/e$, and
$$ e_4\mapsto u_4, \qquad g_7\mapsto v_7,$$
at the orbit $C_p/C_p$. Since all generators of $B$ have now appeared and no further extensions are required, we obtain $M_7\cong B$. Hence $B$ is a minimal $\mathcal O_{C_p}$-diagram of $\DGA$s.

Next, let $\delta:N\to C$ be the minimal model for $C$. A similar argument shows that $N_6\cong M_6$. One may check that the new generators at degree $7$ are coming from the diagram of vector spaces $\underline{W}^7$ given by 
\[\underline{W}^7(C_p/e)=\mathbb{Q}_{\Sigma z_8},\qquad \underline{W}^7(C_p/C_p)=\mathbb{Q}_{\Sigma v_8},\] with the structure map sending $\Sigma z_8\to \Sigma v_8$. It follows from \cite[Proposition 4.1]{santhanam2023equivariant} that $\underline{W}^7$ is injective in $\Vect^*_{C_p}$.
The resulting stage is given by 
$$N_7=\begin{cases}
\Lambda(a_4,b_4,c_7), & \text{at } C_p/e,\\
\Lambda(e_4,g_7), & \text{at } C_p/C_p,\end{cases}$$
with structure maps
$$a_4\mapsto 0,\qquad b_4\mapsto e_4,\qquad c_7\mapsto g_7,$$
and differential
$$d(a_4)=d(b_4)=d(e_4)=d(g_7)=0, \qquad d(c_7)=a_4b_4.$$
The comparison map $\delta_7:N_7\to C$ is given by 
$$a_4\mapsto x_4,\qquad b_4\mapsto y_4,\qquad c_7\mapsto z_7,$$
at the orbit $C_p/e$, and
$$e_4\mapsto u_4, \qquad g_7\mapsto v_7,$$
at the orbit $C_p/C_p$. Hence $C$ as a $\mathcal{O}_{C_p}$-diagram of $\DGA$s is also minimal. This completes the proof.
\end{proof}

\vspace*{0.2cm}

\begin{mysubsection}{The Moduli set of algebras weakly equivalent to $A$}
We define the moduli set of a $\mathcal{O}_G$-diagram of graded algebras $U$ by
$$ \mathcal{M}(U) = \{ D \mid D \text{ is a minimal diagram of DGAs over } C_p \text{ with } H^*(D) \cong U \}/\simeq,$$
where $\simeq$ is the equivalence relation generated by weak equivalences. Of course, this is the $\pi_0$ of an underlying moduli space, but we do not consider that here.
\end{mysubsection}
\begin{prop}
The moduli set $\mathcal{M}(A)=\{B,C\}$.
\end{prop}

\begin{proof}
Let $D$ be any minimal $\mathcal O_{C_p}$-diagram of $\DGA$s such that $H^*(D)\cong A,$ that is, $D$ represents an element of $\mathcal M(A)$. Since $D$ is equivariantly minimal, it follows that $D(C_p/C_p)$ is non-equivariantly minimal. Indeed, minimal $\mathcal O_{C_p}$-diagrams are obtained by successive elementary extensions together with injective envelopes of the newly adjoined generators. The injective-envelope construction does not alter the $C_p/C_p$ level. Therefore, without loss of generality, we may assume
$$D(C_p/C_p)=\Lambda(u'_4,v'_7), \qquad d=0.$$
Now, from the cohomology condition $H^*(D(C_p/e)) \cong \Lambda(x_4,y_4)/\langle x_4y_4\rangle,$ it follows that $D(C_p/e)$ contains cocycles $x'_4,\;y'_4\in D(C_p/e)$ representing the degree-$4$ cohomology classes, together with a generator $ z'_7\in D(C_p/e) $ satisfying $d(z'_7)=x'_4y'_4.$ Let
$$\rho:D(C_p/e)\longrightarrow D(C_p/C_p)$$
denote the structure map. Then necessarily
$$\rho(x'_4)=0, \qquad \rho(y'_4)=\lambda_1u'_4, \qquad \rho(z'_7)=\lambda_2v'_7,$$
for some $\lambda_1,\lambda_2\in\mathbb Q$. Since $y'_4$ represents a nontrivial cohomology class mapping to $u'_4$, we must have $\lambda_1\neq 0$. After rescaling $y'_4$, we may assume  $\rho(y'_4)=u'_4.$ Thus we are reduced to
$$\rho(x'_4)=0, \qquad \rho(y'_4)=u'_4, \qquad \rho(z'_7)=\lambda_2v'_7.$$

\vspace*{0.2cm}

\textbf{Case 1: $\lambda_2\neq 0$.}

After rescaling $z'_7$, we may assume $\rho(z'_7)=v'_7.$ In this case there is a morphism of $\mathcal O_{C_p}$-diagrams
$C\longrightarrow D$ given by
$$x_4\mapsto x'_4, \qquad y_4\mapsto y'_4, \qquad z_7\mapsto z'_7,$$
and
$$u_4\mapsto u'_4, \qquad v_7\mapsto v'_7.$$
This morphism respects the differentials and the structure maps, and induces an isomorphism on cohomology. Hence it is a quasi-isomorphism, and therefore $ D\simeq C.$

\vspace{0.2cm}

\textbf{Case 2: $\lambda_2=0$.}

In this case $\rho(z'_7)=0. $ Since $D$ is injective as an object of $\Vect^*_{C_p}$, the structure map is surjective by \cite[Proposition 4.1]{santhanam2023equivariant}. Therefore the generator $v'_7\in D(C_p/C_p)$ must be realized by some generator $w'_7\in D(C_p/e)$ satisfying $\rho(w'_7)=v'_7.$ By the construction of minimal $\mathcal O_{C_p}$-diagrams via elementary extensions and injective envelopes, the generator $w'_7$ must appear together with an acyclic partner $
sw'_8,$ for which
$$d(w'_7)=sw'_8,\qquad d(sw'_8)=0.$$
Consequently, $D(C_p/e)$ contains a sub-DGA of the form $\Lambda(x'_4,y'_4,z'_7,w'_7,sw'_8)$ with
$$d(z'_7)=x'_4y'_4,\qquad d(w'_7)=sw'_8.$$
Hence there is a morphism of $\mathcal O_{C_p}$-diagrams $B\longrightarrow D$ given by
$$x_4\mapsto x'_4, \qquad y_4\mapsto y'_4, \qquad z_7\mapsto z'_7, \qquad w_7\mapsto w'_7, \qquad sw_8\mapsto sw'_8,$$
and
$$u_4\mapsto u'_4, \qquad v_7\mapsto v'_7. $$
Again, this morphism respects the differentials and the structure maps and induces an isomorphism on cohomology. Therefore it is a quasi-isomorphism, and hence $D\simeq B.$ Since these two cases exhaust all possibilities, every element of $\mathcal M(A)$ is represented by either $B$ or $C$. Since $B$ and $C$ are minimal $\mathcal O_{C_p}$-diagrams and are not isomorphic, it follows from \cite[Theorem 3.8]{LS02} that they are not weakly equivalent. Therefore $\mathcal M(A)=\{B,C\}.$
\end{proof}
%\end{exmp}

\end{document}